\documentclass[11pt]{article}

\usepackage[margin=0.85in]{geometry}
\usepackage[T1]{fontenc}
\usepackage[utf8]{inputenc}
\usepackage{lmodern}
\usepackage{microtype}
\usepackage{amsmath,amssymb,amsthm,mathtools}
\usepackage{hyperref}
\allowdisplaybreaks
\hypersetup{colorlinks=true,linkcolor=blue,citecolor=blue,urlcolor=blue,
  pdftitle={Complex-hyperbolic cycles and Betti-number growth for cocompact lattices in F4(-20)},
  pdfauthor={Baiying Liu, D. B. McReynolds, Brian Wen}}
\newtheorem{theorem}{Theorem}[section]
\newtheorem{proposition}[theorem]{Proposition}
\newtheorem{lemma}[theorem]{Lemma}
\newtheorem{corollary}[theorem]{Corollary}
\theoremstyle{definition}
\newtheorem{definition}[theorem]{Definition}
\theoremstyle{remark}
\newtheorem{remark}[theorem]{Remark}

\newcommand{\A}{\mathbb A}
\newcommand{\C}{\mathbb C}
\newcommand{\Q}{\mathbb Q}
\newcommand{\R}{\mathbb R}
\newcommand{\Z}{\mathbb Z}
\newcommand{\F}{\mathbb F}
\newcommand{\G}{\mathbf G}
\newcommand{\Hg}{\mathbf H}
\newcommand{\Sg}{\mathbf S}
\newcommand{\Fg}{\mathbf F}
\newcommand{\Ng}{\mathbf N}
\newcommand{\Vg}{\mathbf V}
\newcommand{\Bg}{\mathbf B}
\newcommand{\Tg}{\mathbf T}
\newcommand{\Pg}{\mathbf P}
\newcommand{\Ug}{\mathbf U}
\newcommand{\Lg}{\mathbf L}
\newcommand{\Mg}{\mathbf M}
\newcommand{\fg}{\mathfrak g}
\newcommand{\fk}{\mathfrak k}
\newcommand{\fp}{\mathfrak p}
\newcommand{\fu}{\mathfrak u}
\newcommand{\fq}{\mathfrak q}
\newcommand{\ft}{\mathfrak t}
\newcommand{\fn}{\mathfrak n}
\newcommand{\fs}{\mathfrak s}
\newcommand{\fc}{\mathfrak c}

\newcommand{\Jid}{\mathcal J}
\newcommand{\MJoseph}{\mathcal M}
\newcommand{\Cas}{\mathcal C}
\newcommand{\Tint}{\mathcal T}
\newcommand{\FCH}{F_{\mathrm{CH}}}
\newcommand{\vCH}{v_{\mathrm{CH}}}
\newcommand{\PiMin}{\Pi_{\min}}
\newcommand{\CH}{\mathbb H_{\mathbb C}}
\newcommand{\OH}{\mathbb H_{\mathbb O}}
\newcommand{\sym}{\operatorname{sym}}
\newcommand{\Ad}{\operatorname{Ad}}
\newcommand{\Aut}{\operatorname{Aut}}
\newcommand{\Out}{\operatorname{Out}}
\newcommand{\Hom}{\operatorname{Hom}}
\newcommand{\Her}{\operatorname{Her}}
\newcommand{\Spin}{\operatorname{Spin}}
\newcommand{\SU}{\mathrm{SU}}
\newcommand{\SL}{\mathrm{SL}}
\newcommand{\GL}{\mathrm{GL}}
\newcommand{\Sp}{\mathrm{Sp}}
\newcommand{\Mat}{\mathrm{M}}
\newcommand{\ric}{\mathrm{ric}}
\newcommand{\Hilb}{\operatorname{Hilb}}
\newcommand{\tr}{\operatorname{tr}}
\newcommand{\vol}{\operatorname{vol}}
\newcommand{\PD}{\operatorname{PD}}
\newcommand{\core}{\operatorname{core}}
\newcommand{\st}{\mathrm{st}}
\newcommand{\der}{\mathrm{der}}
\newcommand{\Lie}{\operatorname{Lie}}
\newcommand{\res}{\operatorname{res}}
\newcommand{\diag}{\operatorname{diag}}
\newcommand{\spn}{\operatorname{span}}

\title{\textbf{Complex-hyperbolic cycles and Betti-number growth \\ for cocompact lattices in $F_4^{-20}$}}
\author{Baiying Liu, D. B. McReynolds, Brian Wen}
\date{}

\begin{document}
\maketitle

\begin{abstract}
\noindent Every compact Cayley-hyperbolic orbifold has a finite normal manifold cover containing a nonbounding compact immersed totally geodesic complex-hyperbolic surface. For each prescribed first-type arithmetic surface, every component of its pullback is nonzero in rational homology after passage to a suitable finite normal cover, and this persists in further finite covers. Moreover, every cocompact lattice $\Gamma<F_4^{-20}$ has a nested residual normal tower for which the span of first-type surface classes, and hence the fourth and twelfth Betti numbers, is bounded below by a positive constant times $[\Gamma:\Delta]^{2/13}$. For each $s$, a cover of degree at most $C_\Gamma s^{13/2}$ contains $s$ independent such classes. The nonzero surface period is constructed from a harmonic cochain in the Joseph module, a short $A_2$ constant term of an exceptional Eisenstein residue, and finite-adelic unipotent averaging. The growth estimate follows from a highest-root Heisenberg argument at one finite place. The normalized fourth and twelfth Betti numbers nevertheless tend to zero in every residual normal tower.
\end{abstract}


\section{Introduction}

The Cayley hyperbolic plane $X=\OH^2=F_4^{-20}/\Spin(9)$ is the exceptional rank one symmetric space. It is sixteen-dimensional, and its closed quotients are the Cayley-hyperbolic manifolds. By the superrigidity theorems of Corlette and Gromov--Schoen, every lattice in $G_0=F_4^{-20}$ is arithmetic \cite{Corlette,GromovSchoen}, and by Kazhdan's property (T) every such lattice has vanishing first Betti number \cite{BHV}. The cohomology of Cayley-hyperbolic manifolds is therefore both rigid and, compared with the real, complex and quaternionic hyperbolic cases, poorly understood. The compact dual of $X$ is the Cayley projective plane, whose cohomology lives only in degrees $0,8,16$, so no cohomology in degree four or twelve can come from invariant forms. The results of this paper produce such cohomology geometrically, from totally geodesic complex-hyperbolic surfaces, and show that it grows at a definite polynomial rate in suitable towers of finite covers.

Throughout this paper, let $G_0 = F_{4}^{-20}$, $K = \Spin(9)$, and $X = G_0/K = \OH^2$. For  a cocompact lattice $\Gamma<G_0$, let  $M_\Gamma=\Gamma\backslash X$, and $b_j(\Gamma)=\dim_\Q H^j(M_\Gamma,\Q)$ when $\Gamma$ is torsion-free. Then $M_\Gamma$ is a closed, oriented, aspherical manifold of real dimension sixteen, and $b_j(\Gamma)$ is also the $j$th rational Betti number of the group $\Gamma$. A \textbf{residual normal tower} in $\Gamma$ is a nested sequence of finite-index normal subgroups $\Gamma \supset \Delta_1\supset\Delta_2\supset\cdots$ with $\bigcap_n\Delta_n=\{1\}$. Our first main result produces nonbounding complex-hyperbolic surfaces in a finite cover of every closed Cayley-hyperbolic orbifold.

\begin{theorem}[Nonbounding complex-hyperbolic surfaces]\label{thm:main}
Let $\Gamma<F_4^{-20}$ be a cocompact lattice. There is a torsion-free finite-index normal subgroup $\Delta\triangleleft\Gamma$, a closed oriented complex-hyperbolic surface $N$, and a totally geodesic immersion $i\colon N\to M_\Delta$ such that
\[
i_*[N]\neq0\quad\text{in }H_4(M_\Delta,\Q).
\]
The subgroup $\Delta$ can be required to lie in any prescribed finite-index subgroup of $\Gamma$.
\end{theorem}

\begin{corollary}\label{cor:virtual}
Every cocompact lattice $\Gamma<F_4^{-20}$ has a torsion-free finite-index subgroup $\Delta$ with
\[
H^4(\Delta,\Q)\neq0,\qquad H^{12}(\Delta,\Q)\neq0.
\]
Moreover, the Poincar\'e dual $\PD(i_*[N])$ is a nonzero class in $H^{12}(M_\Delta,\Q)$.
\end{corollary}

\begin{proof}
The universal coefficient theorem detects the nonzero rational four-cycle by a degree-four class, and Poincar\'e duality gives its degree-twelve dual. As $X$ is contractible, manifold and group cohomology agree.
\end{proof}

Geometric cycles, that is, totally geodesic submanifolds of locally symmetric spaces arising from reductive subgroups, have been a standard source of cohomology for arithmetic groups since the work of Millson and Raghunathan \cite{MillsonRaghunathan} (see \cite{SchwermerSurvey} for a survey and \cite{SchwermerCycles} for groups of type $F_4$). The usual tool for proving that such a cycle is nonbounding is an intersection argument with a complementary cycle. In the Cayley-hyperbolic plane there is no totally geodesic submanifold of complementary dimension to a complex-hyperbolic surface, so that route is closed, and the nonvanishing here is instead established by an automorphic period. The surfaces in question are of a specific arithmetic kind. A \textbf{first-type surface}, in the precise sense of Definition~\ref{def:first-type}, comes from a rational short $A_2$ subgroup of the ambient $F_4$ that becomes split over its quadratic CM field. The Albert-algebra construction provides such surfaces in every ambient commensurability class, and the second main result says that any one of them can be prescribed in advance.

\begin{theorem}[Lifts of a prescribed first-type surface]\label{thm:prescribed}
Let $M=\Gamma\backslash X$ be a closed Cayley-hyperbolic manifold and let $i\colon N\to M$ be a prescribed compact immersed first-type arithmetic complex-hyperbolic surface. For any finite-index subgroup $\Gamma_*\leq\Gamma$ there is a finite-index normal subgroup $\Delta\triangleleft\Gamma$, contained in $\Gamma_*$, such that every connected component $N_b$ of the pullback
\[
N\times_M M_\Delta
\]
has nonzero immersed fundamental class in $H_4(M_\Delta,\Q)$. The orientations are induced from $N$. This conclusion persists in every further connected finite cover of $M_\Delta$. A single $\Delta$ can be chosen for any prescribed finite collection of such surfaces.
\end{theorem}

The domain of a lifted immersion is allowed to be a finite cover of $N$. Theorem~\ref{thm:prescribed} does not assert nonvanishing downstairs, and Section~\ref{sec:scope} explains why the method does not give it. It also does not assert linear independence for an arbitrary prescribed collection.

The third main result is quantitative. For a closed Cayley-hyperbolic manifold $M$, define
\begin{equation}\label{eq:cycle-span-definition}
\begin{aligned}
\mathcal Z_4(M)&=\spn_{\Q}\{i_*[N]:i\colon N\to M\text{ is a compact first-type surface}\},\\
z_4(M)&=\dim_\Q\mathcal Z_4(M).
\end{aligned}
\end{equation}
Every surface in this definition carries its complex orientation. Since Poincar\'e duality identifies $H_4(M,\Q)$ with $H^{12}(M,\Q)$,
\[
z_4(M_\Delta)\leq b_4(\Delta)=b_{12}(\Delta).
\]

\begin{theorem}[Growth of cycle classes and Betti numbers]\label{thm:growth}
Let $\Gamma<F_4^{-20}$ be a cocompact lattice and let $\Gamma_*\leq\Gamma$ have finite index. There are constants $c,C>0$ and a residual normal tower $\Delta_n\triangleleft\Gamma$ of torsion-free subgroups, all contained in $\Gamma_*$, such that
\[
z_4(M_{\Delta_n})\geq c[\Gamma:\Delta_n]^{2/13}\qquad(n\geq1).
\]
For every integer $s\geq1$, some member of this tower contains $s$ linearly independent first-type complex-hyperbolic surface classes and satisfies
\begin{equation}\label{eq:intro-index-bound}
[\Gamma:\Delta_n]\leq Cs^{13/2}.
\end{equation}
In particular $b_4(\Delta_n)=b_{12}(\Delta_n)\to\infty$. When $M_\Gamma$ is a manifold, the tower can also be chosen so that all pullback components of any fixed finite collection of first-type surfaces in $M_\Gamma$ are nonzero at every level.
\end{theorem}

Once Theorem~\ref{thm:main} is known, Venkataramana's theorem already implies that the virtual fourth Betti number is infinite, because the compact dual has no degree-four cohomology \cite[Theorem~1]{Venkataramana}. Theorem~\ref{thm:growth} is stronger in two ways. It gives an explicit power of the index, with an exponent independent of the lattice, along a single residual normal tower, and it realizes the growth by classes of complex-hyperbolic surfaces rather than by abstract cohomology. The constants may depend on $\Gamma$, $\Gamma_*$, and the prescribed surfaces, but the exponents do not. More explicitly, the construction chooses a residue cardinality $q$ of characteristic at least five and a fixed normal subgroup $\Delta_0\triangleleft\Gamma$ of index $\ell$. For every odd positive integer $m$ it gives a subgroup $\Delta(m)$ with
\begin{equation}\label{eq:intro-depth-bounds}
z_4(M_{\Delta(m)})\geq1+(q-1)q^{8m-1},\qquad [\Gamma:\Delta(m)]<\ell q^{52m},
\end{equation}
and one may take
\[
c=(1-q^{-1})\ell^{-2/13},\qquad C=\ell q^{104}\left(\frac{q}{q-1}\right)^{13/2}.
\]
The tower of Theorem~\ref{thm:growth} is $\Delta_n=\Delta(2n-1)$. These constants are specified once the initial nonzero congruence-level cycle, $\Delta_0$, and the good finite place have been chosen. No claim of optimality is made. The exponent $2/13$ is the ratio $8/52$. Here $52$ is the dimension of $F_4$ and $8=1+7$, where $1$ is the dimension of the center of the highest-root Heisenberg group and $7$ is half the dimension of its quotient by the center. The lower bound should be compared with the sublinear upper bound that follows from L\"uck approximation.

\begin{proposition}[Vanishing normalized growth]\label{prop:zero-density}
Let $\Lambda<F_4^{-20}$ be torsion-free and cocompact, and let $\Lambda_n$ be a residual normal tower in $\Lambda$. Then
\[
\lim_{n\to\infty}\frac{b_4(\Lambda_n)}{[\Lambda:\Lambda_n]}=\lim_{n\to\infty}\frac{b_{12}(\Lambda_n)}{[\Lambda:\Lambda_n]}=0.
\]
\end{proposition}

Thus the towers of Theorem~\ref{thm:growth} have Betti numbers that are unbounded but sublinear in the index. We do not assert unboundedness along every residual normal tower, nor that complex-hyperbolic cycles span all of $H_4$.

We now describe the proof. Arithmeticity gives a totally real field $k$ and a $k$--anisotropic group $\G$ of type $F_4$, and the number-field classification of Albert algebras supplies rational short $A_2$ subgroups $\Hg<\G$ that split over a CM extension $E/k$ \cite[Example~11.2 and Remark~12.5]{GaribaldiPeterssonRacine}. Their noncompact real factor is the $\SU(2,1)$ in $\SU(2,1)\cdot\SU(3)<G_0$ whose orbit is a totally geodesic complex-hyperbolic plane \cite[\S7.4.1]{Kollross}. The nonvanishing of the surface class is proved by exhibiting a closed four-form on a finite cover whose integral over the surface is nonzero, and the form is built from automorphic forms on the split group $\G_E$ over the CM field. The archimedean input is the spherical minimal unitary representation $\PiMin$ of $F_4(\C)$ viewed as a real group, whose Harish-Chandra module is the Joseph bimodule $\MJoseph=U(\mathfrak f_4(\C))/\Jid$. On the $\Spin(9)$--type of highest weight $(2,2,0,0)$, the Casimir identity
\[
\Cas_{\fg_0}=2\Cas_K-\Cas_U-24
\]
gives the eigenvalue $2\cdot32-40-24=0$, so the relative Hodge identity produces a harmonic four-cochain $\FCH$ for the real form $F_4^{-20}$. For the normalized Borel evaluation $\tau$ and the complex-hyperbolic tangent volume $\vCH$, the explicit calculation in Section~\ref{sec:test-vector} gives
\begin{equation}\label{eq:intro-coefficient}
\tau(\FCH(\vCH))\neq0,
\end{equation}
with value $-1/2$ in the specified complex-volume normalization.

The global input is Ginzburg's exceptional Eisenstein residue on the double cover of $F_4$ over $E$, whose constant term along a maximal parabolic is invariant under the split short $\SL(3)$ \cite[\S2.3]{Ginzburg}. After rational placement of the fixed cycle group inside that Levi, and a splitting of the double cover over $\G(\A_k)$ compatible with rational points, this produces a nonzero constant term on the compact arithmetic quotient of the cycle group. Finite-adelic unipotent averaging converts the constant term into a nonzero ordinary surface period, without altering the archimedean harmonic cochain. Descending to a congruence quotient and passing to a common finite cover proves Theorem~\ref{thm:prescribed}, and Theorem~\ref{thm:main} follows.

The growth argument starts from the resulting nonzero cycle class at a congruence level. At a good finite place $v$, its translates generate a unitary module for $\G(k_v)=F_4(k_v)$ with a spherical vector and no invariant vector. An Iwahori--Hecke argument shows that the first congruence subgroup already sees a nontrivial representation of $F_4(\F_q)$, and the highest-root Heisenberg subgroup then yields $1+(q-1)q^{8m-1}$ independent vectors fixed by the principal congruence subgroup of odd depth $m$. These fixed vectors remain in the span of cycle duals, and the congruence index is less than $q^{52m}$, giving the exponent $8/52=2/13$. A fixed normal subgroup at the initial level transfers the estimate to normal covers of an arbitrary lattice in the commensurability class, without any appeal to the congruence subgroup property.

Li's nonvanishing results for quaternionic-hyperbolic arithmetic quotients use classical theta lifting \cite{LiTheta,LiNonvanishing}, which is not available for $F_4^{-20}$. The exceptional residue and its short $A_2$ constant term play the role of the theta lift here, and the Heisenberg argument of Section~\ref{sec:growth} applies to any unitary representation with a spherical vector and no invariant vector, so it may be of independent use.

Sections~\ref{sec:arithmetic}--\ref{sec:test-vector} establish the arithmetic, local, and residual inputs. Sections~\ref{sec:period} and \ref{sec:descent} prove the period and lifting theorems. Section~\ref{sec:growth} proves the quantitative estimates, and section~\ref{sec:scope} records the scope of the geometric conclusion.

\textbf{Notation.} Discrete groups are denoted $\Gamma,\Lambda,\Delta,\Omega$. Algebraic groups are denoted by bold letters such as $\G$, $\Hg$, $\Sg$ and $\Fg$, and bold letters are used for nothing else. Blackboard bold is used for coefficient rings and algebras such as $\Z$, $\Q$, $\R$, $\C$, $\F_q$, the adeles and the octonions, and for the hyperbolic planes $\CH^2$ and $\OH^2$. For a number field $k$, $\A_k$ is its adele ring, $\A_{k,f}$ the finite adeles, $\mathcal O_k$ the ring of integers, and $k_v$ the completion at a place $v$. For an algebraic group over $k$ or $E$ denoted by a bold letter, the same letter in italics with subscript $\infty$ denotes its group of real points, as in $G_\infty=\G(k\otimes_\Q\R)$, and square brackets denote its adelic quotient, as in $[G]=\G(k)\backslash\G(\A_k)$. Compact subgroups are denoted by $K$ with decorations, where $K$ itself is $\Spin(9)$, $K_\infty$ is maximal compact in $G_\infty$, and $K_f$ is a compact open subgroup of $\G(\A_{k,f})$. We write $\Delta\triangleleft_f\Gamma$ and $\Lambda\leq_f\Gamma$ for finite-index normal subgroups and finite-index subgroups, and $\PD\colon H_4(M,\Q)\to H^{12}(M,\Q)$ for Poincar\'e duality on a closed oriented sixteen-manifold. For the compact groups $K<U$ of Section~\ref{sec:local}, $V_K(\nu)$ and $V_U(\nu)$ denote the irreducible modules of highest weight $\nu$, $\rho_K$ and $\rho_U$ the half sums of the positive roots, and $(\cdot,\cdot)$ the inner product on weights induced by the invariant form fixed there. The highest root of $F_4$ is always denoted $\theta$.

\textbf{Acknowledgments and AI disclosure.} The inspiration for this paper came from a paper the second author wrote with Connell and Farb and from a project with Meyer and Stover on totally geodesic submanifolds of arithmetic real rank one lattices. Li's paper on the virtual nonvanishing of second cohomology for cocompact lattices in $\Sp(n,1)$ served as philosophical motivation on the automorphic side as the methods themselves are not directly applicable. ChatGPT was used to locate several references (largely because $\mathrm{F}_4$ is exceptional) and in creating a preliminary proof of Theorem 1.1. The core ideas in the paper came from the authors. Fable 5.1 was also used in the post-production phase for clean up and audits. The authors take full responsibility for all of the content of this paper.

\section{Arithmetic surfaces and rational placement}\label{sec:arithmetic}

\subsection{Arithmetic marking and first type}

Every cocompact lattice in $F_4^{-20}$ is arithmetic \cite{Corlette,GromovSchoen}, so it belongs to a \textbf{cocompact arithmetic commensurability class}, whose defining data are a totally real field $k$, a distinguished real place $v_0$, and a $k$--anisotropic group $\G$ of type $F_4$ such that
\begin{equation}\label{eq:real-data}
\G(k_{v_0})\cong F_4^{-20},\qquad \G(k_v)\text{ is compact for }v\mid\infty,\ v\neq v_0.
\end{equation}
Anisotropy of $\G$ is equivalent to cocompactness of its arithmetic subgroups. We use $v_0$ to identify $\G(k_{v_0})$ with $G_0=F_4^{-20}$ and to view $\G(k)$ as a subgroup of $G_0$. After conjugation, a finite-index subgroup of the ambient lattice lies in $\G(k)$ and is commensurable with $\G(\mathcal O_k)$. All groups of type $F_4$ are simply connected and adjoint. For a place $v$ of $k$ and a subgroup $\Gamma\leq\G(k)$, we write $\Gamma_v$ for the image of $\Gamma$ in $\G(k_v)$. The bold letter $\Hg$ always denotes a cycle group.

\begin{lemma}\label{lem:lattice-rational}
After the fixed arithmetic conjugacy, the entire lattice $\Gamma$ is contained in $\G(k)$.
\end{lemma}

\begin{proof}
Choose a finite-index normal subgroup $\Lambda\triangleleft\Gamma$ contained in $\G(k)$. Borel density makes its adjoint representation absolutely irreducible \cite{BorelDensity}. For $\gamma\in\Gamma$, normality of $\Lambda$ means that $\Ad(\gamma)$ intertwines two representations of $\Lambda$ defined over $k$ on the $k$--form $\fg_k$ of the Lie algebra of $\G$. The intertwining equations are linear over $k$, and their solution space over $\R$ is one-dimensional by absolute irreducibility. Thus $\Ad(\gamma)=a\Theta$ for some $a\in\R^\times$ and $\Theta\in\GL(\fg_k)$. Since $\Ad(\gamma)$ preserves the Lie bracket, $\Theta[x,y]=a[\Theta x,\Theta y]$ for $x,y\in\fg_k$. Choosing $x,y$ with $[\Theta x,\Theta y]\neq0$ and comparing a nonzero coordinate shows $a\in k$, so $\Ad(\gamma)$ is defined over $k$. For type $F_4$ there are no diagram automorphisms and the center is trivial, so the automorphism group of the Lie algebra is $\G$ and $\gamma\in\G(k)$.
\end{proof}

The same argument shows that two conjugations placing $\Gamma$ in $\G(k)$ differ by an element of $\G(k)$.

\begin{definition}\label{def:first-type}
\begin{enumerate}
\item A \textbf{first-type cycle datum} $(k,E,\G,\Hg,Y)$ consists of a quadratic CM extension $E/k$ and a connected $k$--subgroup $\Hg<\G$ with the following properties. The group $\Hg$ is a simply connected form of $A_2$,  which is conjugate to the short $A_2$ subgroup $\Hg_{\st}$ of Section~\ref{sec:split-pair} over an algebraic closure of $k$. $\Hg_E$ is split, and
\[
\Hg(k_{v_0})\cong\SU(2,1),\qquad \Hg(k_v)\text{ is compact for }v\mid\infty,\ v\neq v_0.
\]
The plane $Y\cong\CH^2\subset X=\OH^2$ is the fixed point set of the compact group $C_\G(\Hg)(k_{v_0})$.
\item A \textbf{rational arithmetic subgroup of $\G$} is a subgroup $\Gamma_0\leq\G(k)$ that is commensurable with $\G(\mathcal O_k)$, that is, $\Gamma_0\cap\G(\mathcal O_k)$ has finite index in both $\Gamma_0$ and $\G(\mathcal O_k)$. The same terminology is used for $\Hg$, with $\Hg(k)\cap\G(\mathcal O_k)$ in place of $\G(\mathcal O_k)$.
\item Let $\Gamma\leq\G(k)$ be a cocompact lattice in the commensurability class, placed as in Lemma~\ref{lem:lattice-rational}. A \textbf{first-type surface} in $\Gamma\backslash X$ is an immersion $i\colon N\to\Gamma\backslash X$ of a compact connected orbifold for which there is a first-type cycle datum $(k,E,\G,\Hg,Y)$, a finite-index subgroup $\Lambda\leq\Gamma\cap\Hg(k)$, and a finite covering $\Lambda\backslash Y\to N$ whose composite with $i$ is the map
\[
\Lambda\backslash Y\longrightarrow\Gamma\backslash X
\]
induced by $Y\hookrightarrow X$.
\end{enumerate}
\end{definition}

In Definition \ref{def:first-type}, the group $C_\G(\Hg)(k_{v_0})$ is compact, because it commutes with the noncompact group $\Hg(k_{v_0})$ and $G_0$ has real rank one. Its fixed point set $Y$ is a connected totally geodesic submanifold. For $x\in Y$, the Cartan involution at $x$ preserves the centralizer $\Hg(k_{v_0})$ of this compact group, so the orbit of $\Hg(k_{v_0})$ through $x$ is totally geodesic, and its tangent space at $x$ is the space of tangent vectors fixed by the compact group, which is also the tangent space of $Y$. Hence $Y$ is this unique totally geodesic orbit of $\Hg(k_{v_0})$.

Since $\Gamma\cap\Hg(k)$ is commensurable with $\Hg(k)\cap\G(\mathcal O_k)$, the group $\Lambda$ in item (3) is a rational arithmetic subgroup of $\Hg$. If $(k,E,\G,\Hg,Y)$ is a first-type cycle datum and $\gamma\in\G(k)$, then $(k,E,\G,\gamma\Hg\gamma^{-1},\gamma Y)$ is one as well. Consequently every component of the pullback of a first-type surface to a finite cover of $\Gamma\backslash X$ is a first-type surface, and the notion does not depend on the conjugation in Lemma~\ref{lem:lattice-rational}.

In the usual description $\Hg=\SU(D,\ast)$, where $D$ is a central simple algebra of degree three over $E$ with a unitary involution $\ast$. First type means $D\cong\Mat(3,E)$ (see \cite[\S\S2.2--2.3]{HoodaTori} for the unitary-group description). Thus the definition concerns the actual rational subgroup and not merely its real isomorphism type. By the classification of algebraic groups, the splitting condition gives $\Hg_E\cong\SL(3)$.

\subsection{The split short \texorpdfstring{$A_2$}{A2} pair}\label{sec:split-pair}

We fix the conventions for the root computations used later. Use the orthonormal coordinates $e_1,\ldots,e_4$ for the $F_4$ root system, with simple roots
\begin{equation}\label{eq:simple-roots}
\alpha_1=e_2-e_3,\quad \alpha_2=e_3-e_4,\quad \alpha_3=e_4,\quad \alpha_4=\tfrac12(e_1-e_2-e_3-e_4).
\end{equation}
In this subsection and in Lemma~\ref{lem:rational-placement}, $\Fg$ is a split group of type $F_4$ over a field of characteristic zero, with a split maximal torus $\Tg_{\st}$ whose root system $\Phi=\Phi(\Fg,\Tg_{\st})$ is identified with the $F_4$ root system in these coordinates. We denote the field by $E$, because the main case is the CM field of a first-type cycle datum, and we write $\overline E$ for an algebraic closure. For each root $\beta$, let $\Ug_\beta$ be its root subgroup. Let $\Hg_{\st}$ be the subgroup generated by $\Ug_{\pm\alpha_3}$ and $\Ug_{\pm\alpha_4}$. These roots generate the short $A_2$ subsystem
\[
\Phi_H=\{\pm\alpha_3,\ \pm\alpha_4,\ \pm(\alpha_3+\alpha_4)\}.
\]
Let $\Sg_{\st}$ be the subgroup generated by the root subgroups $\Ug_\beta$ for
\[
\beta\in\Phi_S=\{\pm(e_2-e_3),\ \pm(e_1+e_3),\ \pm(e_1+e_2)\}.
\]
These are the roots orthogonal to $\Phi_H$, they form a long $A_2$ subsystem, and $\Phi_H$ is in turn the set of roots orthogonal to $\Phi_S$. The two subgroups commute by the Chevalley commutator formula, which we recall below.

\begin{proposition}[Chevalley commutator formula {\cite[\S3, Lemma~15]{Steinberg}}]\label{Chevalley commutator formula}
Let $\Mg$ be a split semisimple algebraic group over a field $F$, let $\Tg\subseteq\Mg$ be a split maximal torus, and let $\Phi=\Phi(\Mg,\Tg)$ be its root system. For each $\gamma\in\Phi$, fix a Chevalley parametrization $x_\gamma\colon\mathbf G_a\to\Ug_\gamma$ of the root subgroup. Let $\alpha,\beta\in\Phi$ with $\alpha\neq\pm\beta$. For a fixed ordering of the factors, there exist integers $C_{\alpha,\beta;i,j}$ such that, for all $s,t\in F$,
\[
[x_\alpha(s),x_\beta(t)]=\prod_{\substack{i,j\geq1\\ i\alpha+j\beta\in\Phi}}x_{i\alpha+j\beta}\bigl(C_{\alpha,\beta;i,j}\,s^it^j\bigr),
\]
where $[x,y]=xyx^{-1}y^{-1}$.
\end{proposition}

For $\alpha\in\Phi_H$ and $\beta\in\Phi_S$ we have $\|i\alpha+j\beta\|^2=i^2+2j^2\geq3$ for all positive integers $i,j$, so $i\alpha+j\beta$ is not an $F_4$ root. The product in Proposition~\ref{Chevalley commutator formula} is therefore empty, which gives $[\Ug_\alpha,\Ug_\beta]=1$ for all $\alpha\in\Phi_H$ and $\beta\in\Phi_S$. Hence $\Hg_{\st}$ and $\Sg_{\st}$ commute. The following calculation fixes the isogeny types of $\Hg_{\st}$ and $\Sg_{\st}$, which matters when comparing the two factors and their coverings.

\begin{lemma}[The short $A_2$ subgroup and its long $A_2$ centralizer]\label{JScommute}
The groups $\Hg_{\st}$ and $\Sg_{\st}$ commute, and each is isomorphic to $\SL(3)$. The multiplication homomorphism
\[
\Hg_{\st}\times\Sg_{\st}\longrightarrow\Fg,\qquad (h,s)\longmapsto hs,
\]
has image the subgroup generated by $\Hg_{\st}$ and $\Sg_{\st}$. Its kernel has order three and projects isomorphically onto the center of each factor. Thus, after identifying the two centers, the image is isomorphic to $(\SL(3)\times\SL(3))/\mu_3$, with $\mu_3$ embedded diagonally.
\end{lemma}

\begin{proof}
A split simply connected algebraic group with root system $A_2$ is isomorphic to $\SL(3)$. Since $F_4$ is simply connected, the cocharacter lattice of $\Tg_{\st}$ is generated by the coroots. In the coordinates $(e_1,e_2,e_3,e_4)$ one verifies that this coroot lattice is
\[
\mathcal Y=\{(z_1,z_2,z_3,z_4)\in\Z^4:z_1+z_2+z_3+z_4\text{ is even}\}.
\]
The short factor's coroot lattice is generated by $2e_4$ and $e_1-e_2-e_3-e_4$, and the long factor's by $e_1+e_2$ and $e_2-e_3$. A vector in the rational span of the first pair has the form $(b,-b,-b,2a-b)$, so integrality and the even-sum condition give $a,b\in\Z$. A vector in the rational span of the second pair has the form $(a,a+b,-b,0)$, and integrality gives $a,b\in\Z$. Thus each factor's coroot lattice is saturated in $\mathcal Y$, so each factor is simply connected and its maximal torus maps injectively into $\Tg_{\st}$.

The matrix whose rows are the four generators,
\[
\begin{pmatrix}
0&0&0&2\\
1&-1&-1&-1\\
1&1&0&0\\
0&1&-1&0
\end{pmatrix},
\]
has determinant of absolute value six. Thus the direct sum of the two coroot lattices has covolume $6$ in $\Z^4$, whereas $\mathcal Y$ has covolume $2$, so the direct sum has index three in $\mathcal Y$. The kernel of the multiplication homomorphism therefore has order three. It is central, since $hs=1$ gives $h=s^{-1}\in\Hg_{\st}\cap\Sg_{\st}$ and the two groups commute. Since the restriction of the multiplication homomorphism to each factor is injective, the kernel projects isomorphically onto both centers.
\end{proof}

\begin{lemma}[Centralizers of the two factors]\label{lem:centralizer}
\begin{enumerate}
\item Let $\Hg_E<\Fg$ be a split subgroup conjugate over $\overline E$ to $\Hg_{\st}$, let $\Tg_H$ be a split maximal torus of $\Hg_E$, and put $\Lg_H=C_\Fg(\Tg_H)$. Then $\Sg_E:=\Lg_H^{\der}$ is split, commutes with $\Hg_E$, and satisfies $C_\Fg(\Hg_E)=\Sg_E$.
\item Let $\Sg_E<\Fg$ be a split subgroup conjugate over $\overline E$ to $\Sg_{\st}$, let $\Tg_S$ be a split maximal torus of $\Sg_E$, and put $\Lg_S=C_\Fg(\Tg_S)$. Then $\Hg_E:=\Lg_S^{\der}$ is split, commutes with $\Sg_E$, and satisfies $C_\Fg(\Sg_E)=\Hg_E$.
\end{enumerate}
In both cases the pair $(\Hg_E,\Sg_E)$ is conjugate over $\overline E$ to $(\Hg_{\st},\Sg_{\st})$, and the two constructions are inverse to each other.
\end{lemma}

\begin{proof}
We prove (1). The cocharacter lattice of the maximal torus $\Tg_{\st}\cap\Hg_{\st}$ of $\Hg_{\st}$ is generated by $2e_4$ and $e_1-e_2-e_3-e_4$, so a root $\beta=(b_1,b_2,b_3,b_4)$ is trivial on it precisely when $b_4=0$ and $b_1-b_2-b_3=0$. The $F_4$ roots satisfying these conditions are $\{\pm(e_1+e_2),\pm(e_1+e_3),\pm(e_2-e_3)\}$, the long $A_2$ system $\Phi_S$. Hence $C_\Fg(\Tg_{\st}\cap\Hg_{\st})=\Tg_{\st}\Sg_{\st}=(\Tg_{\st}\cap\Hg_{\st})\Sg_{\st}$.

The group $\Lg_H$ is the centralizer of a split torus, hence a Levi subgroup containing a split maximal torus of $\Fg$, and $\Lg_H^{\der}$ is generated by root subgroups for that torus. In particular $\Sg_E$ is split. Over $\overline E$ choose $x$ with $x\Hg_{\st}x^{-1}=\Hg_E$. After multiplying $x$ by an element of $\Hg_E$ we may assume that $x$ carries $\Tg_{\st}\cap\Hg_{\st}$ to $\Tg_H$. Then $\Lg_H=\Tg_H\cdot x\Sg_{\st}x^{-1}$, so $\Sg_E=x\Sg_{\st}x^{-1}$. It commutes with $\Hg_E$ by Lemma~\ref{JScommute}, and $x$ conjugates the standard pair to $(\Hg_E,\Sg_E)$. If $y$ centralizes $\Hg_E$, then $y\in\Lg_H$, so $y=ts$ with $t\in\Tg_H$ and $s\in\Sg_E$. Since $s$ centralizes $\Hg_E$, so does $t$, hence $t\in Z(\Hg_E)$. By Lemma~\ref{JScommute} this center lies in $\Sg_E$, so $y\in\Sg_E$. Part (2) follows by the same argument with the roles of the two factors interchanged, since the roots trivial on $\Tg_{\st}\cap\Sg_{\st}$ are those orthogonal to $\Phi_S$, which form $\Phi_H$. Applying (1) and (2) to the standard pair shows that the two constructions are inverse to each other.
\end{proof}

\subsection{First-type surfaces in every ambient class}

\begin{lemma}[The Albert-algebra pair]\label{lem:splitting-over-E}
Let $A=\Her_3(C,\gamma)$ be an Albert algebra over $k$ with $C$ an octonion algebra,and let $E=k(u)\subset C$ be a totally imaginary quadratic subfield generated by a nonzero trace-zero element $u$. Let $\Sg=\Aut(C/E)$ act entrywise on $A$, and put $\G=\Aut(A)$ and $\Hg=C_\G(\Sg)$. Then $\G_E$ is split, and for an identification of $\G_E$ with $\Fg$ the pair $(\Hg_E,\Sg_E)$ consists of split subgroups and is conjugate over $\overline E$ to $(\Hg_{\st},\Sg_{\st})$. In particular $\Hg$ and $\Sg$ are connected, each is isomorphic over $E$ to $\SL(3)$ and is the centralizer of the other, and the kernel of the multiplication map $\Hg_{E}\times\Sg_{E}\to\G_{E}$ is a diagonally embedded copy of the group $\mu_3$ of cube roots of unity.
\end{lemma}

\begin{proof}
The isomorphism class of an Albert algebra over a number field is determined by its real places \cite[Example~11.2]{GaribaldiPeterssonRacine}. Since $E$ has no real places, $A_E=A\otimes_kE\cong\Her_3(\mathbb O_{\mathrm{split}},I_3)$, where $\mathbb O_{\mathrm{split}}$ is the split octonion algebra over $E$. Hence $\G_E=\Aut(A_E)$ is split, and we identify it with $\Fg$.

In $C_E=C\otimes_kE$, the two idempotents $p_1,p_2$ of $E\otimes_kE\cong E\times E$ give a Zorn presentation
\[
C_E=Ep_1\oplus Ep_2\oplus W\oplus W^*,\qquad \dim_EW=3,
\]
where $W=\{x\in C_E:p_1x=x=xp_2\}$ and $W^*$ is its dual. An automorphism $g$ fixing $p_1$ and $p_2$ acts by $g$ and $g^{-T}$ on $W$ and $W^*$, and preservation of the cross products gives precisely $\det g=1$. Thus $\Sg_E\cong\SL(W)$ is split, connected and of dimension eight.

We compare $\Sg_E$ with $\Sg_{\st}$. Let $\Tg_S$ be a split maximal torus of $\Sg_E$. It lies in a split maximal torus of $\Fg$, and after conjugation by an element of $\Fg(E)$ we may assume that this torus is $\Tg_{\st}$. The weights of $\Tg_{\st}$ on $A_E$ are zero, with multiplicity three, and the $24$ short roots, each with multiplicity one. The group $\Sg_E$ fixes pointwise the nine-dimensional subalgebra $A'=\Her_3(E,\gamma)\otimes_kE$, so at least six short roots vanish on the two-dimensional torus $\Tg_S$. The roots vanishing on $\Tg_S$ form a closed subsystem of rank at most two, and the only such subsystems of $F_4$ containing six short roots are the short $A_2$ subsystems, which the Weyl group permutes transitively. After a further conjugation by a representative in $\Fg(E)$ of a Weyl element, these roots are therefore $\Phi_H$. The tori $\Tg_S$ and $\Tg_{\st}\cap\Sg_{\st}$ are both two-dimensional and lie in the common kernel of $\Phi_H$ in $\Tg_{\st}$, whose identity component is two-dimensional, so they coincide. The sum of the weight spaces of $\Tg_{\st}$ for the weights in $\{0\}\cup\Phi_H$ is nine-dimensional and contains $A'$, hence equals $A'$. For $\beta\in\Phi_S$ and such a weight $\nu$, the vector $\nu+\beta$ is neither zero nor a short root, so the root space of $\beta$ annihilates $A'$. By the representation theory of $\SL(2)$, the root space of a short root $\beta$ maps the zero weight space onto the weight space of $\beta$. For a long root $\beta\notin\Phi_S$ there is $\nu\in\Phi_H$ with $\langle\nu,\beta^\vee\rangle=-1$, and the root space of $\beta$ maps the weight space of $\nu$ onto that of $\nu+\beta$. Hence the annihilator of $A'$ in the Lie algebra of $\Fg$ is spanned by the Lie algebra of $\Tg_S$ and the root spaces of $\Phi_S$, that is, it is the Lie algebra of $\Sg_{\st}$. It contains the Lie algebra of $\Sg_E$, which also has dimension eight, so $\Sg_E=\Sg_{\st}$ after these conjugations.

Lemma~\ref{lem:centralizer}(2) now shows that $\Hg_E=C_\Fg(\Sg_E)$ is split and that the pair $(\Hg_E,\Sg_E)$ is conjugate to the standard pair. The remaining assertions follow from Lemmas~\ref{JScommute} and \ref{lem:centralizer}.
\end{proof}

\begin{proposition}\label{prop:arithmetic-existence}
Every cocompact arithmetic commensurability class in $F_4^{-20}$ has a first-type cycle datum. Consequently every compact Cayley-hyperbolic orbifold admits a compact immersed totally geodesic complex-hyperbolic $2$--orbifold, which becomes a surface after finite coverings.
\end{proposition}

\begin{proof}
By \cite[Theorem~9.3]{GaribaldiPeterssonRacine}, we may write $\G=\Aut(A)$ for an Albert algebra $A/k$. Over a number field Albert algebras are reduced and their isomorphism classes are determined by the real completions \cite[Example~11.2 and Remark~12.5]{GaribaldiPeterssonRacine}. We may therefore write
\[
A=\Her_3(C,\gamma),\qquad \gamma=\diag(\gamma_1,\gamma_2,\gamma_3),
\]
with $C$ an octonion algebra over $k$, where $\Her_3(C,\gamma)$ is the Jordan algebra of $3\times3$ matrices $x$ over $C$ with $\gamma^{-1}\bar x^{T}\gamma=x$ under the Jordan product $x\circ y=\tfrac12(xy+yx)$. At every real place in \eqref{eq:real-data} the algebra $C$ is the division octonion algebra, and $\gamma$ is indefinite at $v_0$ and definite at the other real places.

Choose a nonzero trace-zero element $u\in C$. Then $\bar u=-u$, so $N_C(u)=u\bar u=-u^2$ is totally positive, where $\bar u$ is octonion conjugation and $N_C$ is the norm. Hence $E=k(u)\subset C$ is a CM quadratic field. Let $\Sg=\Aut(C/E)$, acting entrywise on $A$, and $\Hg=C_\G(\Sg)$. By Lemma~\ref{lem:splitting-over-E} the group $\Hg$ is a simply connected form of $A_2$, it is conjugate over an algebraic closure to $\Hg_{\st}$, and $\Hg_E$ is split. At every real place $v$ the group $\Sg(k_v)$ is compact, as a closed subgroup of the automorphism group of the real division octonions, and $\Hg(k_v)$ is a real form of $\SL(3,\C)$ which is compact when $\G(k_v)$ is. It is not compact at $v_0$. Otherwise $\Hg(k_{v_0})\Sg(k_{v_0})$ would be a compact subgroup of rank four. It would lie in a maximal compact subgroup, which is isomorphic to $\Spin(9)$ and also has rank four, and the roots of $\Hg$ for a common maximal torus would form a short $A_2$ subsystem of $F_4$ inside the root system of $\Spin(9)$. This is impossible, since distinct short roots of $\Spin(9)$ are orthogonal or opposite. As $G_0$ has real rank one, $\Hg(k_{v_0})$ is the real form $\SU(2,1)$ of real rank one. Thus $(k,E,\G,\Hg,Y)$ is a first-type cycle datum, with $Y$ as in Definition~\ref{def:first-type}. In classical terms $\Hg$ is the special unitary group of the hermitian form $\gamma$ on $E^3$, acting on the subalgebra $\Her_3(E,\gamma)$ fixed by $\Sg$, and $Y$ is the standard totally geodesic complex-hyperbolic plane \cite[\S7.4.1]{Kollross}.

Let $\Gamma\leq\G(k)$ be a lattice in the class. The intersection $\Gamma\cap\Hg(k)$ is a rational arithmetic subgroup of $\Hg$. Since $\Hg<\G$ and $\G$ is $k$--anisotropic, $\Hg$ is $k$--anisotropic as well. The compactness criterion \cite[Theorem~5.6(ii)]{BorelAdeles}, applied to the connected semisimple group $\Hg$, makes $\Hg(k)\backslash\Hg(\A_k)$ compact, and hence $(\Gamma\cap\Hg(k))\backslash Y$ compact. The induced map $(\Gamma\cap\Hg(k))\backslash Y\to\Gamma\backslash X$ is a totally geodesic immersion and a first-type surface, and its domain is a manifold when $\Gamma$ is torsion-free.
\end{proof}

The normalizer of $\Hg$ in $\G$, which stabilizes the plane $Y$, has identity component $\Hg\Sg$ with $\Sg=C_\G(\Hg)$, of index at most two. The construction is unchanged, up to finite covers, if an arithmetic surface is formed using this normalizer, and for this it suffices to consider $\Hg\Sg$. Indeed $(\Hg\Sg)/\Hg$ is compact at every real place, and the image of an arithmetic subgroup of $\Hg\Sg$ in the finite-adelic points of $(\Hg\Sg)/\Hg$ lies in a compact set, so its image in the full adelic points of $(\Hg\Sg)/\Hg$ lies in a compact set as well. Rational points are closed and discrete there, so this image is finite, and the kernel of the map to it is a finite-index subgroup lying in $\Hg(k)$. Thus replacing the full stabilizer by the short factor retains the prescribed complex-hyperbolic surfaces up to finite covering.

\subsection{Rational placement}

\begin{lemma}[Rational placement]\label{lem:rational-placement}
Let $\Hg_E<\Fg$ be a split subgroup conjugate over $\overline E$ to $\Hg_{\st}$. Then some $r_0\in\Fg(E)$ satisfies $r_0\Hg_Er_0^{-1}=\Hg_{\st}$.
\end{lemma}

\begin{proof}
Let $\Sg_E=C_\Fg(\Hg_E)$ and let $\Tg_S$ be a split maximal torus of $\Sg_E$, which is split by Lemma~\ref{lem:centralizer}. Extend $\Tg_S$ to a split maximal torus $\Tg$ of $\Fg$. By Lemma~\ref{lem:centralizer} the group $\Hg_E$ is the derived group of the Levi subgroup $C_\Fg(\Tg_S)$, so it is generated by root subgroups of $\Tg$. Split maximal tori are $\Fg(E)$--conjugate, so there is $g\in\Fg(E)$ with $g\Tg g^{-1}=\Tg_{\st}$, and $g\Hg_Eg^{-1}$ is generated by the root subgroups of $\Tg_{\st}$ for a closed subsystem $\Phi'$ of $\Phi$. We claim that $\Phi'=w(\Phi_H)$ for an element $w$ of the Weyl group. Over $\overline E$ choose $x$ with $x\Hg_{\st}x^{-1}=g\Hg_Eg^{-1}$. After multiplying $x$ by an element of $g\Hg_Eg^{-1}$ we may assume that $x$ carries $\Tg_{\st}\cap\Hg_{\st}$ to $\Tg_{\st}\cap g\Hg_Eg^{-1}$. Then $x\Tg_{\st}x^{-1}$ and $\Tg_{\st}$ are maximal tori of the centralizer of the latter torus, which is $x\Tg_{\st}\Sg_{\st}x^{-1}$ and normalizes $g\Hg_Eg^{-1}$. After multiplying $x$ by an element of this centralizer we may assume that $x$ normalizes $\Tg_{\st}$, which proves the claim. Since $\Fg$ is split, $w^{-1}$ has a representative $n\in N_\Fg(\Tg_{\st})(E)$. Setting $r_0=ng\in\Fg(E)$ gives
\[
r_0\Hg_Er_0^{-1}=n(g\Hg_Eg^{-1})n^{-1}=\Hg_{\st}.\qedhere
\]
\end{proof}

\begin{lemma}[Placement compatible with the real pairs]\label{lem:approximation}
Fix a first-type cycle datum and an $E$--isomorphism $\G_E\cong\Fg$ with $\Fg$ split. For each real place $v$ of $k$, write $E_v=E\otimes_kk_v\cong\C$ and identify $\Fg(E_v)$ with $F_4(\C)$ so that $\Tg_{\st}(E_v)$ is the complexification of the maximal torus $T_K$ of the groups $K<U$ and $G_0$ of Section~\ref{sec:local}, compatibly with the root coordinates \eqref{eq:simple-roots}. The \textbf{standard pair} is $(G_0,G_0\cap\Hg_{\st}(E_v))$ at $v=v_0$ and $(U,U\cap\Hg_{\st}(E_v))$ at the other real places. At every real place $v$ there is $t_v\in\Fg(E_v)$ conjugating the actual real pair $(\G(k_v),\Hg(k_v))$ to the standard pair. These conjugators may be chosen so that every neighborhood of $(t_v)_v$ in the product of the groups $\Fg(E_v)$ contains the image of some $r\in\Fg(E)$ with
\[
r\Hg_Er^{-1}=\Hg_{\st}.
\]
\end{lemma}

\begin{proof}
Complex conjugation of $\fg$ with respect to $\fg_0$ or to $\fu_0$ maps each root space of $\ft$ to the opposite one, so it preserves the Lie algebra of $\Hg_{\st}(E_v)$. Since $\pm\alpha_3$ are the only roots of $\Phi_H$ that are roots of $K$, the second member of the standard pair is $\SU(2,1)$ at $v_0$ and $\SU(3)$ at the other places. To construct $t_v$, first conjugate $\G(k_v)$ to $G_0$ or to $U$, using that real forms of $F_4(\C)$ of the same type are conjugate, and let $H'$ be the image of $\Hg(k_v)$. By Lemma~\ref{lem:centralizer} the centralizer $S'$ of $H'$ in $G_0$ or $U$ is a real form of a conjugate of $\Sg_{\st}(E_v)$. It is compact at $v_0$ because $G_0$ has real rank one and $H'$ is noncompact. After a further conjugation in $G_0$ or $U$, a maximal torus of $S'$ therefore lies in $T_K$, and by Lemma~\ref{lem:centralizer} the complexification of $H'$ is then generated by the root subgroups of a short $A_2$ subsystem of the roots of $\ft$. Every such subsystem consists of one pair $\pm e_i$ and two pairs of roots with half-integral coordinates, and the Weyl group of $K$, which consists of the signed permutations of the coordinates, permutes these subsystems transitively. A representative in $N_K(T_K)$ completes the conjugation to the standard pair.

Start with $r_0$ from Lemma~\ref{lem:rational-placement}. Both $t_v$ and $r_0$ carry $\Hg_{E_v}$ to $\Hg_{\st}$, so $r_0^{-1}t_v$ lies in the normalizer of $\Hg_{E_v}$ in $\Fg(E_v)$. Because $C_\Fg(\Hg_E)=\Sg_E$, conjugation embeds the quotient of this normalizer by $(\Hg_E\Sg_E)(E_v)$ into $\Out(\SL(3))\cong\Z/2\Z$. The Weyl group of $F_4$ contains $-1$, which also lies in the Weyl group of $K$. Let $n_0\in N_K(T_K)$ represent it. Then $n_0$ normalizes $G_0$, $U$, $K$ and $\Hg_{\st}(E_v)$, hence both standard pairs, and it induces an outer automorphism of $\Hg_{\st}$, since $-1$ is not in the Weyl group of $A_2$. As $r_0^{-1}n_0t_v=(r_0^{-1}n_0r_0)(r_0^{-1}t_v)$, replacing $t_v$ by $n_0t_v$ where necessary places $r_0^{-1}t_v$ in $(\Hg_E\Sg_E)(E_v)$.

The connected group $\Hg_E\Sg_E$ is split. Its Bruhat big cell, together with weak approximation in $E$, shows that its $E$--points are dense in the product of its complex points at the finitely many archimedean places. Approximating $r_0^{-1}t_v$ there and multiplying by $r_0$ gives the desired $r$.
\end{proof}

The rational subgroup and its plane remain fixed in these lemmas. The conjugator is an auxiliary placement used to evaluate a constant term. It does not replace the prescribed arithmetic surface by another.

\section{The harmonic four-cochain in the Joseph module}\label{sec:local}

\subsection{Conventions and compact types}

In this section, we aim to construct the harmonic four-cochain that later on leads to the nonvanishing homology class. Let $U<F_4(\C)$ be a compact real form, with $\fu_0=\Lie(U)\subset\fg=\mathfrak f_4(\C)$. Choose $K=\Spin(9)<U$, put $\fk_0=\Lie(K)$, and write
\[
\fu_0=\fk_0\oplus\fq_0,\qquad \fg_0=\fk_0\oplus i\fq_0\cong\mathfrak f_4^{-20},\qquad \fp=(i\fq_0)\otimes_\R\C.
\]
Thus $\fp$ is the complexification of the tangent space $i\fq_0$ of $X=G_0/K$ at the base point, and as a $K$--module it is the sixteen-dimensional spin representation. Let $B$ be the multiple of the Killing form on $\fg$ for which long roots have squared length two, and let $(\cdot,\cdot)$ be the induced inner product on weights, so that the orthonormal coordinates $e_1,\ldots,e_4$ of \eqref{eq:simple-roots} are orthonormal for it. In these coordinates the fundamental weights of $F_4$ are $e_1+e_2$, $2e_1+e_2+e_3$, $\tfrac12(3e_1+e_2+e_3+e_4)$ and $e_1$, in the order of \eqref{eq:simple-roots}. Note that $B$ is negative definite on $\fu_0$.

Choose a basis $X_1,\ldots,X_{36}$ of $\fk_0$ that is orthonormal for the positive inner product $-B$. The compact Casimir is
\[
\Cas_K=-\sum_{i=1}^{36}X_i^2.
\]
Its eigenvalue on a highest-weight module $V_\nu$ is $(\nu,\nu+2\rho_K)$, where $\rho_K$ is half the sum of the positive roots of $K$. We choose a maximal torus $T_K\subset K$, which is also a maximal torus of $U$, put $\ft=\Lie(T_K)\otimes_\R\C$, and identify the roots of $\ft$ in $\fg$ with the $F_4$ roots in the coordinates of \eqref{eq:simple-roots} in such a way that the simple roots of $K$ are
\begin{equation}\label{Ksimpleroots}
e_1-e_2,\qquad e_2-e_3,\qquad e_3-e_4,\qquad e_4,
\end{equation}
so that $\rho_K=\tfrac12(7,5,3,1)$.

Let $\Jid\subset U(\fg)$ be the Joseph ideal \cite{Joseph}. The bimodule $\MJoseph=U(\fg)/\Jid$ is the spherical minimal Harish-Chandra module by \cite[Remark~2.3(2)]{Tamori}. Its infinitesimal character is the $F_4$ entry of Table~2 there, and its unitary globalization $\PiMin$ is supplied by \cite[Corollary~5.1]{Tamori}. Moreover,
\begin{equation}\label{eq:compact-types}
\MJoseph|_U=\bigoplus_{n\geq0}V_U(n\theta),\qquad \theta=e_1+e_2.
\end{equation}
By the Harish-Chandra isomorphism, the infinitesimal character is encoded by one weight parameter up to the Weyl group. From \cite[\S2]{Tamori}, that parameter has coordinates $(\tfrac12,\tfrac12,1,1)$ in the basis of fundamental weights, that is,
\begin{equation}\label{eq:eta}
\eta=(4,\tfrac32,1,\tfrac12),
\end{equation}
and $\rho_U=\tfrac12(11,5,3,1)$. There is one copy of each compact type in \eqref{eq:compact-types}. Indeed, the associated graded Joseph quotient is the coordinate ring of the minimal nilpotent orbit closure. The precise quadratic-ideal statement is recalled in \cite[\S2]{ArakawaMoreau}. That closure is the affine cone over the highest-root orbit in $\mathbb P(\fg)$, with homogeneous coordinate ring $\bigoplus_{n\geq0}V_U(n\theta)$, and the compact group splits the filtration equivariantly.

The Casimir element of the form $B$ is $\Cas_\fg=-\sum_{i=1}^{52}Z_i^2\in U(\fg)$ for a $-B$--orthonormal basis $Z_1,\ldots,Z_{52}$ of $\fu_0$. Its class in $\MJoseph$ is the scalar
\begin{equation}\label{eq:complex-Casimir}
c_\Jid=\|\eta\|^2-\|\rho_U\|^2=\frac{39}{2}-39=-\frac{39}{2}.
\end{equation}

\subsection{A scalar partial Casimir}

For a $-B$--orthonormal basis $Y_1,\ldots,Y_{16}$ of $\fq_0$, put
\[
\Cas_\fq=-\sum_{i=1}^{16}Y_i^2\in U(\fg).
\]

\begin{lemma}\label{lem:partial-Casimir}
The class of $\Cas_\fq$ in $\MJoseph$ is $-6\cdot1$, that is, $\Cas_\fq+6\cdot1\in\Jid$.
\end{lemma}

\begin{proof}
The adjoint action of $K$ preserves $\fk_0$ and the form $-B$, hence also the orthogonal complement $\fq_0$ and its $-B$--orthonormal bases. Thus the class $[\Cas_\fq]$ is $K$--invariant. The complexification of the real Lie algebra $\fg_0=\mathfrak f_4^{-20}$ is the simple algebra $\fg$, and the minimal nilpotent orbit in $\fg$ does not meet $\fp$ by \cite[Fact~3.2]{Tamori}. Hence $\MJoseph^K=\C\cdot1$ by \cite[Lemma~3.4(1)(a)]{Tamori}, so $[\Cas_\fq]$ is a scalar.

The element $-\sum_iY_i\odot Y_i$ of $S^2(\fg)$ is mapped to $\Cas_\fq$ by the symmetrization map
\[
\sym\colon S^2(\fg)\longrightarrow U(\fg),\qquad X\odot Y\longmapsto\tfrac12(XY+YX),
\]
and corresponds under the form $-B$ to the negative orthogonal projection of $\fu_0$ onto its sixteen-dimensional subspace $\fq_0$. Averaging over $U$ replaces this projection by $16/52$ times the identity, and symmetrization commutes with the average, so
\[
\int_U\Ad(u)\Cas_\fq\,du=\frac{16}{52}\Cas_\fg.
\]
A scalar class is unchanged by averaging, and \eqref{eq:complex-Casimir} gives $[\Cas_\fq]=(16/52)(-39/2)=-6$.
\end{proof}

\subsection{The real-form Casimir}

Let $L_Z$ and $R_Z$ be left and right multiplication on $\MJoseph$. Right multiplication is an antirepresentation, and the adjoint action of $U$ on $\MJoseph=U(\fg)/\Jid$ differentiates to the action $L_Z-R_Z$ of $\fu_0$.

Every $Z\in\fg$ can be written uniquely as $Z=Z_1+iZ_2$ with $Z_1,Z_2\in\fu_0$. Let $\sigma$ denote compact conjugation, $\sigma(Z_1+iZ_2)=Z_1-iZ_2$. Regard $\fg$ as a real Lie algebra. Under the identification
\[
\fg\otimes_\R\C\cong\fg\oplus\fg,\qquad Z\otimes c\longmapsto(cZ,c\,\sigma Z),
\]
an element $Z\in\fg$ has complexified coordinates $(Z,\sigma Z)$ and acts on $\MJoseph$ by $\pi(Z)=L_Z-R_{\sigma Z}$. On the real form $\fg_0=\fk_0\oplus i\fq_0$ this gives
\[
X\in\fk_0\longmapsto L_X-R_X,\qquad iY\in i\fq_0\longmapsto i(L_Y+R_Y).
\]
This is the real-form inclusion in the complex group, not the action of a single complex factor.

\begin{lemma}\label{lem:real-Casimir}
Let $\Cas_K$ and $\Cas_U$ denote the Casimir operators of the adjoint actions of $K$ and $U$ on $\MJoseph$, and $\Cas_{\fg_0}$ the Casimir operator of the action of $\fg_0$ just described. As operators on $\MJoseph$,
\begin{equation}\label{eq:real-Casimir}
\Cas_{\fg_0}=2\Cas_K-\Cas_U-24.
\end{equation}
\end{lemma}

\begin{proof}
For $-B$--orthonormal bases $\{X_i\}_{i=1}^{36}$ of $\fk_0$ and $\{Y_j\}_{j=1}^{16}$ of $\fq_0$,
\begin{align*}
\Cas_U&=-\sum_{i=1}^{36}(L_{X_i}-R_{X_i})^2-\sum_{j=1}^{16}(L_{Y_j}-R_{Y_j})^2,\\
\Cas_K&=-\sum_{i=1}^{36}(L_{X_i}-R_{X_i})^2,\\
\Cas_{\fg_0}&=-\sum_{i=1}^{36}(L_{X_i}-R_{X_i})^2-\sum_{j=1}^{16}(L_{Y_j}+R_{Y_j})^2.
\end{align*}
The last formula uses the $B$--orthonormal basis $iY_j$ of the noncompact tangent space. Since left and right multiplications commute, expansion yields
\[
\Cas_{\fg_0}=2\Cas_K-\Cas_U+2(L_{\Cas_\fq}+R_{\Cas_\fq}),
\]
and Lemma~\ref{lem:partial-Casimir} makes the last term $-24$.
\end{proof}

\subsection{The cohomological compact type}

The root system of $\fk_\C=\fk_0\otimes_\R\C$ and the weights of the spin representation $\fp$ are
\[
\Phi(\fk_\C)=\{\pm e_i,\ \pm e_i\pm e_j:i<j\},\qquad \operatorname{Wt}(\fp)=\bigl\{\tfrac12(\pm e_1\pm e_2\pm e_3\pm e_4)\bigr\}.
\]
Set $\mu=2\theta=(2,2,0,0)$. We claim that the wedge of the four spin vectors of weights
\begin{equation}\label{eq:highest-spin-weights}
\tfrac12(e_1+e_2\pm e_3\pm e_4)
\end{equation}
is a highest-weight vector of weight $\mu$ in $\bigwedge^4\fp$, and that $V_K(\mu)$ occurs with multiplicity one there. The sum of the four weights is $\mu$, and weights add under wedging. A weight of $\bigwedge^4\fp$ is a sum of four distinct elements of $\operatorname{Wt}(\fp)$, so its first two coordinates are at most $2$, and both equal $2$ only for the four elements in \eqref{eq:highest-spin-weights}. Thus $\mu$ is the only weight of $\bigwedge^4\fp$ of the form $(2,2,*,*)$, and its weight space is the line spanned by the displayed wedge. For a positive root $\alpha$ of $K$, either one of the first two coordinates of $\mu+\alpha$ equals $3$, or $\mu+\alpha$ has the form $(2,2,*,*)$ and differs from $\mu$. In both cases $\mu+\alpha$ is not a weight of $\bigwedge^4\fp$, so the wedge is annihilated by the positive root vectors of $K$, which proves both claims.

The highest-weight vector of $V_U(\mu)$ is also a highest-weight vector for $K$, so $V_K(\mu)$ occurs in $V_U(\mu)$, with multiplicity one because the $\mu$--weight space of $V_U(\mu)$ is a line. With $\rho_K=\tfrac12(7,5,3,1)$, the two Casimir eigenvalues are
\[
c_K(\mu)=(\mu,\mu+2\rho_K)=32,\qquad c_U(\mu)=(\mu,\mu+2\rho_U)=40.
\]
Equation \eqref{eq:real-Casimir} therefore gives
\begin{equation}\label{eq:zero-Casimir}
\Cas_{\fg_0}|_{V_K(\mu)\subset V_U(\mu)}=0.
\end{equation}
Recall that $\PiMin$ is the unitary globalization of $\MJoseph$ \cite[Corollary~5.1]{Tamori}, and let $\PiMin^\infty$ be its space of smooth vectors. For a smooth $G_0$--module $V$, the spaces $C^j(\fg_0,K;V)=\Hom_K(\bigwedge^j\fp,V)$ with the differential $d$ recalled in the proof below form the relative Lie algebra complex, whose cohomology is $H^j(\fg_0,K;V)$ \cite[Chapter~I]{BorelWallach}. When $V$ is unitary, $d$ has a formal adjoint $d^*$ and a cochain with $dF=d^*F=0$ is called harmonic.

\begin{proposition}\label{prop:harmonic-cochain}
Any nonzero $K$--map from the unique $V_K(\mu)$ in $\bigwedge^4\fp$ to its copy in $V_U(\mu)\subset\MJoseph$, extended by zero on the other $K$--types, defines a smooth relative cochain
\[
\FCH\in\Hom_K\bigl(\textstyle\bigwedge^4\fp,\PiMin^\infty\bigr)
\]
satisfying $d\FCH=d^*\FCH=0$.
\end{proposition}

\begin{proof}
The image consists of smooth $K$--finite vectors of the ambient unitary representation. We prove the relative Hodge identity with the present signs (see \cite[Chapter~II]{BorelWallach}). Let $\{P_i\}_{i=1}^{16}$ be a $B$--orthonormal basis of the real noncompact tangent space $i\fq_0$ and $\{X_a\}_{a=1}^{36}$ a $-B$--orthonormal basis of $\fk_0$. Write $\epsilon_i$ and $\iota_i$ for exterior multiplication and contraction on the exterior factor, $\kappa$ for the action of $\fk_0$ on the exterior factor, and $\pi$ for the infinitesimal action on the coefficients,
\[
\pi(X)v=\frac{d}{dt}\Big|_{t=0}\PiMin(\exp(tX))v,\qquad X\in\fg_0.
\]
Since $[i\fq_0,i\fq_0]\subset\fk_0$, on relative cochains
\[
d=\sum_i\pi(P_i)\epsilon_i,\qquad d^*=-\sum_i\pi(P_i)\iota_i,
\]
where the adjoint formula uses unitarity. Write $\pi_i=\pi(P_i)$. Expanding with $\iota_j\epsilon_i+\epsilon_i\iota_j=\delta_{ij}$ gives
\begin{align*}
dd^*+d^*d&=-\sum_{i,j}\pi_i\pi_j\epsilon_i\iota_j-\sum_{i,j}\pi_j\pi_i(\delta_{ij}-\epsilon_i\iota_j)\\
&=-\sum_i\pi_i^2-\sum_{i,j}\pi([P_i,P_j])\epsilon_i\iota_j=-\sum_i\pi_i^2-\sum_a\pi(X_a)\kappa(X_a).
\end{align*}
For the last equality, invariance of $B$ identifies the matrix of $\kappa(X_a)$ with the coefficients of $[P_i,P_j]$ in the $-B$--orthonormal basis $X_a$. On the $K$--invariant relative complex, $\kappa(X_a)=-\pi(X_a)$. Therefore
\[
dd^*+d^*d=-\sum_i\pi(P_i)^2+\sum_a\pi(X_a)^2=-\pi(\Cas_{\fg_0}).
\]
There is no additional finite-dimensional coefficient twist. The right-hand side vanishes on $\FCH$ by \eqref{eq:zero-Casimir}, so
\[
0=\langle(dd^*+d^*d)\FCH,\FCH\rangle=\|d^*\FCH\|^2+\|d\FCH\|^2.\qedhere
\]
\end{proof}

\begin{remark}
For comparison with cohomological induction, let $\fq'\subset\fg$ be the parabolic subalgebra defined by $e_1+e_2$, which is stable under the Cartan involution of $\fg_0$. The lowest compact type of the module $A_{\fq'}(0)$ is also $V_K(\mu)$. Four noncompact roots are positive on $e_1+e_2$, and the semisimple part of the Levi subgroup is locally $\Sp(1,2)$, whose compact dual symmetric space is the quaternionic projective plane. The cohomology formula \cite[Theorem~3.3]{VoganZuckerman} therefore gives one-dimensional cohomology in degrees $4,8,12$. We do not need an isolation statement for this module, as the concrete harmonic cochain above, together with its global period, suffices.
\end{remark}

\section{The residual realization and quadratic base change}\label{sec:residual}

Let $E/k$ be the CM field of the prescribed first-type cycle datum. Since $E$ has no real places, the Hasse principle for Albert algebras gives $\G_E\cong\Fg$, where $\Fg/E$ is split of type $F_4$ \cite[Example~11.2]{GaribaldiPeterssonRacine}. Fix such an isomorphism. If $d=[k:\Q]$, then
\[
G_\infty=\G(k\otimes_\Q\R)\subset F_\infty=\Fg(E\otimes_\Q\R)\cong F_4(\C)^d.
\]
At $v_0$ the inclusion is a rank-one real form and at the other places it is a compact real form. It is essential that the field $E$ is allowed to depend on the prescribed surface. At each archimedean place of $E$ we identify the corresponding factor of $F_\infty$ with $F_4(\C)$ as in Lemma~\ref{lem:approximation}, and a vector is called spherical if it is fixed by the compact real form $U$ of Section~\ref{sec:local} in each factor.

\subsection{A residual copy with nonzero Borel constant term}

Let $\widetilde\Fg(\A_E)$ denote the Matsumoto double cover in \cite{Ginzburg}, a central extension of $\Fg(\A_E)$ by $\{\pm1\}$ obtained from the local Hilbert-symbol covers of $\Fg(E_w)$. A function or representation on it is called genuine if the central $\{\pm1\}$ acts by the nontrivial character. It has canonical splittings over $\Fg(E)$ and over unipotent subgroups. For a unipotent $E$--subgroup $\Ug$ we write $[U]=\Ug(E)\backslash\Ug(\A_E)$, a compact quotient, and view functions on $\widetilde\Fg(\A_E)$ as functions on $\Ug(\A_E)$ through the canonical splitting. The archimedean cover splits uniquely, since $F_4(\C)$ is topologically simply connected. Let $p\colon\widetilde\Fg(\A_E)\to\Fg(\A_E)=F_\infty\times\Fg(\A_{E,f})$ be the covering map, where $\A_{E,f}$ is the ring of finite adeles. The finite-adelic preimage $p^{-1}(\{1\}\times\Fg(\A_{E,f}))$ commutes with the lift of $F_\infty\times\{1\}$, since otherwise the commutator, as a function of a connected archimedean variable, would be a nontrivial continuous map to $\{\pm1\}$. Thus
\begin{equation}\label{eq:cover-product}
\widetilde\Fg(\A_E)=F_\infty\times\widetilde\Fg(\A_{E,f}).
\end{equation}
Use the standard split Borel $\Bg=\Tg_{\st}\Ng$ of $\Fg$ whose positive roots are determined by the simple roots \eqref{eq:simple-roots}. For an automorphic function $f$ on $\Fg(E)\backslash\widetilde\Fg(\A_E)$, write
\[
f^{\Ng}(g)=\int_{\Ng(E)\backslash\Ng(\A_E)}f(ng)\,dn,
\]
with quotient measure of mass one, and use the same convention for other unipotent groups.

\begin{lemma}[Spherical uniqueness for the complex group]\label{lem:spherical-uniqueness}
Two irreducible spherical Harish-Chandra modules for $F_4(\C)$, viewed as a real group, with the same infinitesimal character are isomorphic.
\end{lemma}

\begin{proof}
Put $\fs=\fg\oplus\fg$ and $\fc=\{(Z,Z):Z\in\fg\}$, and let
\[
\mathcal W=U(\fs)/U(\fs)\fc.
\]
This is the cyclic $(\fs,U)$--module generated by the class $e$ of $1$, which is fixed under the adjoint $U$--action. The adjoint $U$--action is locally finite, and the PBW theorem identifies $\operatorname{gr}\mathcal W$ with $S(\fs/\fc)$. Since $\fs=\fc\oplus(\fg\oplus0)$, the quotient $\fs/\fc$ is identified $U$--equivariantly with $\fg\oplus0$.

We claim that $\mathcal W^U=Z(U(\fs))e$. One inclusion is clear. Let $w\in\mathcal W^U$ have filtration degree $n$, with degree-$n$ part $p\in\operatorname{gr}_n\mathcal W\cong S^n(\fg\oplus0)$. Then $p$ is $U$--fixed, hence invariant under the first factor $\fg$, and the second factor acts trivially on $S(\fg\oplus0)$, so $p$ is invariant under all of $\fs$. Hence $z_n=\sym(p)$ commutes with $\fs$ and therefore with $U(\fs)$, where $\sym$ sends a commutative monomial to the average of all orderings of its factors. It follows that $z_n\in Z(U(\fs))$, and subtracting $z_ne$ from $w$ lowers the degree. The claim follows by induction on the filtration degree.

For an infinitesimal character $\chi$, let $\mathcal W_\chi=\mathcal W/N_\chi$, where $N_\chi=\sum_{z\in Z(U(\fs))}(z-\chi(z))\mathcal W$. Since $\mathcal W^U=Z(U(\fs))e$ and $ze\equiv\chi(z)e$ modulo $N_\chi$, exactness of $U$--invariants on locally finite $U$--modules shows that $\mathcal W_\chi^U$ is spanned by the image of $e$, so $\dim\mathcal W_\chi^U\leq1$. If a spherical irreducible module with character $\chi$ exists, it is a quotient of $\mathcal W_\chi$, so the fixed line is nonzero and is generated by $e$. Every proper $(\fs,U)$--submodule of $\mathcal W_\chi$ misses that line, since $e$ is cyclic, and compact averaging maps each such submodule to zero. By linearity, their sum still misses the line, hence is proper and is the unique maximal proper submodule. Its irreducible quotient is the only possible spherical irreducible module with character $\chi$.
\end{proof}

This is the spherical case of the scalar-compact-type uniqueness phenomenon studied in \cite{Zhu}. The proof above supplies the case needed here.

In the next two results we work in the setting of \cite[\S2.3]{Ginzburg}, which fixes an arbitrary global field in \S2.1 and so applies to the present CM field $E$. In normalized genuine Borel induction the parameter is $s=(s_1,s_2,s_3,s_4)$, and the exceptional residue is at
\[
s_0=(\tfrac12,\tfrac12,1,1).
\]
For holomorphic section data $f_s$, put
\[
P(s)=(2s_1-1)(2s_2-1)(s_3-1)(s_4-1),\qquad \mathcal R(f)=P(s)E(\,\cdot\,,s;f_s)\big|_{s=s_0},
\]
where $E(g,s;f_s)=\sum_{\gamma\in\Bg(E)\backslash\Fg(E)}f_s(\gamma g)$ for $g\in\widetilde\Fg(\A_E)$. This highest residue is square-integrable \cite[\S2.3]{Ginzburg}. The genuine inducing representation of the covering torus is generally not a character of the whole torus, only of its maximal abelian subgroup. The parameter specifies its unramified twists, as in the construction of \cite[\S2.3]{Ginzburg}.

\begin{lemma}[A spherical highest residue with nonzero constant term]\label{lem:residue-constant-term}
The section data $f_s$ can be chosen to be spherical at every complex place and so that the full Borel constant term of $\mathcal R(f)$ is nonzero. The surviving Borel term has normalized parameter $-\eta$ at each complex place, and $\mathcal R(f)$ has infinitesimal character $(\eta,\eta)$ there.
\end{lemma}

\begin{proof}
At a complex place the cover splits, since $F_4(\C)$ is simply connected. With $|z|_\C=z\bar z$, the parameter $s_0$ has infinitesimal character $(\eta,\eta)$, with $\eta$ as in \eqref{eq:eta}. The longest-Weyl intertwiner is nonzero on the spherical vector. Indeed, it factors into rank-one factors, which up to positive Haar constants are
\[
\int_\C(1+|z|^2)^{-t-1}\,dx\,dy=\frac{\pi}{t},\qquad \operatorname{Re}t>0,
\]
and every root parameter at $s_0$ is positive. Since $s_0$ is strictly dominant, at every place the local intertwining integrals converge absolutely near $s_0$ for every Weyl element and are holomorphic there.

At unramified finite places $v$ of $E$ outside a large enough finite set $S$ containing the places above $2$, the global intertwining factors of the Borel constant term $E_{\Ng}(g, s; f_s) = \int_{\Ng(E) \setminus \Ng(\A_E)} E(ng,s; f_s)$ are
\[
\frac{\zeta_E^S(\langle s,n_\alpha\alpha^\vee\rangle)}{\zeta_E^S(\langle s,n_\alpha\alpha^\vee\rangle+1)},\qquad n_\alpha=\begin{cases}2&\alpha\text{ long},\\1&\alpha\text{ short},\end{cases}
\]
where $\zeta_E^S(x)=\prod_{v\notin S}(1-q_v^{-x})^{-1}$ and $q_v$ is the residue-field size at $v$. The modified coroots $n_\alpha\alpha^\vee=2\alpha$ have simple-root pairings equal to one at $s_0$, and all nonsimple positive-root pairings are integers at least two. The four simple roots therefore supply the four poles canceled by $P(s)$, with nonzero residue, while the other factors are finite and nonzero. Near $s_0$ the constant term, and hence the Eisenstein series, is singular only along the four hyperplanes $\langle s,n_\alpha\alpha^\vee\rangle=1$ with $\alpha$ simple, so $P(s)E_{\Ng}(\,\cdot\,,s;f_s)$ is regular at $s_0$. 

Since the Eisenstein series is induced from cuspidal data on the covering torus, its cuspidal components along all standard parabolic subgroups other than the Borel vanish by the constant-term formula \cite[§II.1.7]{MW}. Furthermore, by \cite[Proposition I.3.4 and §I.4.10]{MW}, the singularities of a meromorphic family of automorphic forms are determined by those of its cuspidal components. These results apply to the present adelic double cover by [19, §§I.1.2–I.1.3]. Consequently, \(P(s)E(\cdot,s;f_s)\) is holomorphic near \(s_0\).

For finite places $v$ inside $S$, choose an inducing vector $a_v$ and a compactly supported locally constant function $\psi_v$ on $\Ng(E_v)$ with integral one. The section prescribed on the open Bruhat cell by $f_{v,s}(w_0^{-1}n)=\psi_v(n)a_v$ extends smoothly by zero and has longest-intertwiner value $a_v$ at the identity. The value at the identity of the global constant term is obtained by applying the automorphic functional of the genuine representation of the covering torus to the tensor product of the local values. This functional is nonzero, so after enlarging $S$ the vectors $a_v$ can be chosen with nonzero image. These choices produce a nonzero highest-residue constant term.

A Weyl element contributing all four poles must invert every simple root, so it must be $w_0$. Other terms may have partial poles but vanish in the highest residue. The surviving Borel term has normalized parameter $-\eta$, or unnormalized character $\rho_U-\eta$, at each complex place. In simple-coroot coordinates the latter is $(1/2,1/2,0,0)$. Finally, for an archimedean central element $z$, multiply $dR(z)E=\chi_s(z)E$ by $P(s)$ and evaluate the regular family at $s_0$ to get $dR(z)\mathcal R(f)=\chi_{s_0}(z)\mathcal R(f)$.
\end{proof}

We call the closure in $L^2(\Fg(E)\backslash\widetilde\Fg(\A_E))$ of the span of the residues $\mathcal R(f)$ and their right translates the \textbf{exceptional residual space}. Its vectors that are finite under a maximal compact subgroup are automorphic forms, its smooth vectors are smooth automorphic functions, and constant-term identities proved for automorphic forms extend to smooth vectors by continuity.

\begin{proposition}\label{prop:residual}
The square-integrable exceptional residual space contains a smooth archimedean copy of $\PiMin^{\otimes d}$, fixed at a finite level, on which the full Borel constant term is nonzero. We may choose an intertwining map
\[
\Tint\colon(\PiMin^{\otimes d})^\infty\longrightarrow C^\infty\bigl(\Fg(E)\backslash\widetilde\Fg(\A_E)\bigr)
\]
into that residual space so that
\begin{equation}\label{eq:spherical-CT}
\bigl(\Tint(1^{\otimes d})\bigr)^{\Ng}(1)=c_0\neq0.
\end{equation}
At infinity its Borel constant term lies in normalized induction of parameter $(-\eta,-\eta)$, with $\eta$ as in \eqref{eq:eta}.
\end{proposition}

\begin{proof}
Let $v=R(f)$ be the nonzero spherical residue supplied by Lemma \ref{lem:residue-constant-term},
put $L=U^d$, and let
\[
\mathcal H
=
\overline{\operatorname{span}_{\mathbb C}
\{R(g)v:g\in F_\infty\}}
\]
be the closed cyclic subrepresentation generated by $v$ in the
exceptional residual space. Since $v$ is fixed by a compact open
subgroup of the finite-adelic cover and the finite and archimedean
actions commute, the entire space $\mathcal H$ is fixed by that
subgroup.

We first show that
\[
\mathcal H^L=\mathbb Cv.
\]
Let $\mathfrak s_\infty$ denote the complexified Lie algebra of
$F_\infty$. The subspace
\[
\mathcal U(\mathfrak s_\infty)v
\]
is dense in $\mathcal H$. Indeed, suppose $w\in\mathcal H$ is
orthogonal to this subspace. The matrix coefficient
\[
g\longmapsto \langle R(g)v,w\rangle
\]
is right $L$-invariant and descends to a Laplace eigenfunction on
$F_\infty/L$, since $v$ is an eigenvector of the center of the
enveloping algebra. By analytic elliptic regularity, this function
is real analytic. All its derivatives at the identity vanish by
assumption, so it vanishes identically by connectedness.
Cyclicity therefore gives $w=0$.

Let $P_L$ denote the orthogonal projection onto $\mathcal H^L$,
given by averaging over $L$ with respect to probability Haar
measure. For $D\in\mathcal U(\mathfrak s_\infty)$, we have
\[
P_L(Dv)
=
\int_L R(l)Dv\,dl
=
\left(\int_L\operatorname{Ad}(l)D\,dl\right)v.
\]
By the first step of the proof of Lemma~4.1, applied at each
archimedean place, and the infinitesimal character of $v$, the
right-hand side belongs to $\mathbb Cv$. Density and continuity
of $P_L$ now give
\[
\mathcal H^L=\mathbb Cv.
\]

To prove irreducibility, let $\mathcal H'\subseteq\mathcal H$ be
a closed $F_\infty$-invariant subspace and let $P'$ be the
orthogonal projection onto $\mathcal H'$. By unitarity, $P'$
commutes with the $F_\infty$-action. Consequently,
\[
P'v\in\mathcal H^L=\mathbb Cv.
\]
Since $P'$ is idempotent, either $P'v=0$ or $P'v=v$.
Cyclicity implies that $\mathcal H'=0$ or
$\mathcal H'=\mathcal H$. Thus $\mathcal H$ is irreducible.

Its Harish-Chandra module is spherical with infinitesimal
character $(\eta,\eta)$ at every complex place. The module
$\mathcal M$ has the same properties by
\cite[Remark~2.3(2) and Table~2]{Tamori}. Hence Lemma~4.1,
applied at each archimedean place, gives a unitary equivalence
\[
\Pi_{\min}^{\otimes d}\cong\mathcal H
\]
carrying $\mathbf 1^{\otimes d}$ to a nonzero multiple of $v$.

By Lemma \ref{lem:residue-constant-term}, there exists
\[
g=(g_\infty,\widetilde g_f)
\in F_\infty\times\widetilde F(\mathbb A_{E,f})
\]
such that $v_N(g)\neq0$. Write $g_\infty=b_\infty l_\infty$
by the archimedean Iwasawa decomposition, where
$b_\infty\in B_\infty$ and $l_\infty\in L$. Sphericity and the
Borel transformation law give
\[
v_N(g_\infty,\widetilde g_f)
=
\chi_{-\eta}^{\mathrm{un}}(b_\infty)
v_N(1,\widetilde g_f),
\]
where $\chi_{-\eta}^{\mathrm{un}}$ denotes the unnormalized
Borel character of exponent $\rho_U-\eta$ at each complex
place. Hence
\[
v_N(1,\widetilde g_f)\neq0.
\]
Since finite right translation commutes with the archimedean
action, composing the above realization with
$R(\widetilde g_f)$ gives an intertwining map $T$ satisfying
\[
\bigl(T(\mathbf 1^{\otimes d})\bigr)_N(1)
=c_0\neq0.
\]
The translated copy remains fixed by a compact open subgroup
of the finite-adelic cover.

Finally, restricting the resulting unitary intertwining map to
smooth vectors gives
\[
T:(\Pi_{\min}^{\otimes d})^\infty
\longrightarrow
C^\infty\bigl(F(E)\backslash
\widetilde F(\mathbb A_E)\bigr).
\]
At fixed finite level, local Sobolev estimates imply continuity
of point evaluation in the smooth-vector topology. Integration
over the compact unipotent quotient $[N]$ therefore defines a
continuous constant-term functional. The Borel transformation
law extends from the Harish-Chandra module to the smooth
globalization by continuity. Thus the Borel constant term of
this realization lies in normalized induction of parameter
$(-\eta,-\eta)$ at every complex place.
\end{proof}

\subsection{The constant term on the short Levi}

Let $\Pg_1$ be the maximal parabolic with derived Levi generated by $\alpha_1,\alpha_3,\alpha_4$, and write its radical as $\Vg_1$. Its derived Levi is the commuting product of a long $\SL(2)$ and the short $\Hg_{\st}\cong\SL(3)$. Let $\Vg_{\st}$ be the radical of the smaller standard parabolic with derived Levi $\Hg_{\st}$.

The double cover splits on $\Hg_{\st}$ with a splitting compatible with the root-group and rational splittings. Indeed, the normalized Brylinski--Deligne quadratic form has value one on a short $F_4$ coroot and value two on a long $F_4$ coroot \cite[Proposition~4.15]{BrylinskiDeligne}. The coroots of $\Hg_{\st}$ are long $F_4$ coroots, so restriction is twice the normalized quadratic form for $\SL(3)$. In the quadratic Hilbert-symbol pushout every resulting symbol is squared and is therefore trivial. The canonical lifts of the root groups consequently satisfy the ordinary Steinberg relations for $\SL(3)$ and define the splitting. This construction commutes with localization and with rational points, and at almost all places it is the integral splitting. Since $\SL(3)$ over a field is generated by its root groups and is perfect, no additional quadratic character can alter those compatible local splittings.

\begin{proposition}\label{prop:short-CT}
For every smooth vector $\varphi$ of the exceptional residual space, using the canonical splitting on the short $\SL(3)$,
\begin{equation}\label{eq:short-CT}
\varphi^{\Vg_{\st}}(h)=\varphi^{\Ng}(1),\qquad h\in\Hg_{\st}(\A_E).
\end{equation}
The identity holds equally for every right translate of $\varphi$.
\end{proposition}

\begin{proof}
The constant term along $\Vg_1$ is trivial on the short $\SL(3)$ by \cite[\S2.3, Proposition~1 and Corollary~1]{Ginzburg}. Concretely, if $x$ lies in the long $\SL(2)$ factor and $h\in\Hg_{\st}(\A_E)$, then $\varphi^{\Vg_1}(xh)=\varphi^{\Vg_1}(x)$. Let $\Ug_{\alpha_1}$ be the positive root subgroup of the long $\SL(2)$ factor, so that $\Vg_{\st}=\Ug_{\alpha_1}\Vg_1$. Unfolding gives
\[
\varphi^{\Vg_{\st}}(h)=\int_{[U_{\alpha_1}]}\varphi^{\Vg_1}(uh)\,du=\int_{[U_{\alpha_1}]}\varphi^{\Vg_1}(u)\,du=\varphi^{\Vg_{\st}}(1).
\]
Now let $\Ng_H=\Ng\cap\Hg_{\st}$ be the upper triangular subgroup of the short $\SL(3)$, so that $\Ng=\Ng_H\Vg_{\st}$. Unfolding again gives
\[
\varphi^{\Ng}(1)=\int_{[N_H]}\varphi^{\Vg_{\st}}(u)\,du=\int_{[N_H]}\varphi^{\Vg_{\st}}(1)\,du=\varphi^{\Vg_{\st}}(1),
\]
since $[N_H]$ has quotient measure one. This proves \eqref{eq:short-CT}. The residual space is stable under right translation, so the same reasoning applies to every translated vector.
\end{proof}

\begin{remark}\label{rem:short-CT-direct}
For the reader's convenience we indicate a direct argument for \eqref{eq:short-CT}, independent of the local analysis in \cite{Ginzburg}. Let $\varphi$ be an automorphic form in the exceptional residual space and put $\varphi_H(h)=\varphi^{\Vg_{\st}}(h)$ for $h\in\Hg_{\st}(\A_E)$. This is an automorphic form on $\SL(3)$ whose constant term along $\Ng_H$ is the restriction of $\varphi^{\Ng}$. By Lemma~\ref{lem:residue-constant-term} the function $\varphi^{\Ng}$ comes from the single Weyl element $w_0$, so the covering torus acts on it from the left through the genuine representation with unnormalized exponent $\rho_U-\eta$. The torus of $\Hg_{\st}$ is central in the covering torus, because the Brylinski--Deligne form takes the value two on the coroots $\alpha_3^\vee$ and $\alpha_4^\vee$, and $\rho_U-\eta$ vanishes on these coroots. Hence the constant term of $\varphi_H$ along $\Ng_H$ is left invariant under the Borel subgroup of $\Hg_{\st}(\A_E)$. The cuspidal components of $\varphi_H$ along the other parabolic subgroups vanish, because $\varphi$ is a residue of Borel Eisenstein series. By \cite[I.3 and I.4.11]{MW} the form $\varphi_H$ is square-integrable and generates a unitary representation that embeds, through the constant term, in the space of functions left invariant under the Borel subgroup. At every place the only irreducible subrepresentation of that space is the trivial one, so $\varphi_H$ is constant. This gives \eqref{eq:short-CT} for automorphic forms, and for smooth vectors by continuity.
\end{remark}

\subsection{A rationally compatible splitting over the original field}

Recall that $\G_E\cong\Fg$, so extension of scalars gives an inclusion $\G(\A_k)\subset\Fg(\A_E)$. Every element of $\G(\A_k)$ has two lifts to $\widetilde\Fg(\A_E)$. The next two lemmas give a continuous homomorphism $s_G$ choosing a lift for every element, which allows us to restrict automorphic functions from $\widetilde\Fg$ to $\G$ without making a sign choice at every point.

\begin{lemma}[Triviality of the pulled-back central symbol]\label{lem:central-symbol}
For a place $v$ of $k$, the central map defining the product of the pulled-back local double covers is
\begin{equation}\label{eq:central-symbol}
K_2(k_v)\longrightarrow\{\pm1\},\qquad z\longmapsto\prod_{w\mid v}\Hilb_w(\res_{E_w/k_v}z),
\end{equation}
where $\Hilb_w\colon K_2(E_w)\to\{\pm1\}$ is the quadratic Hilbert-symbol map. This map is trivial at every place.
\end{lemma}

\begin{proof}
$K_2$ of a field is generated by Steinberg symbols. At a nonsplit nonarchimedean place, restriction of the quaternion class multiplies its local invariant by two. Equivalently, for $a,b\in k_v^\times$,
\[
(a,b)_{E_w,2}=(a,N_{E_w/k_v}(b))_{k_v,2}=(a,b^2)_{k_v,2}=1.
\]
At a split place the two identical symbols have product one, and at a real place the extension field is complex and the symbol is trivial.
\end{proof}

\begin{lemma}\label{lem:quadratic-splitting}
The double cover pulled back from $\widetilde\Fg(\A_E)$ to $\G(\A_k)$ has a continuous homomorphic splitting
\[
s_G\colon\G(\A_k)\longrightarrow\widetilde\Fg(\A_E).
\]
It agrees on $\G(k)$ with the canonical rational splitting and agrees with the integral local splittings at almost every finite place.
\end{lemma}

\begin{proof}
We use the Brylinski--Deligne extension of $\G$ by $K_2$ attached to the Weyl-invariant quadratic form taking value one on short coroots. For simply connected groups this extension is classified by that form and has no nontrivial automorphisms \cite[Theorem~7.2 and \S7.3(i)]{BrylinskiDeligne}, so by the functoriality of the classification it is compatible with extension of scalars. Over $E$ it is the normalized split extension giving the Matsumoto cover, by \cite[Proposition~4.15 and Construction~10.3]{BrylinskiDeligne}.

Evaluation of the $K_2$--extension at $k_v$ surjects onto $\G(k_v)$, the fiber being a Zariski locally trivial torsor over the spectrum of a field. Lift an element to this extension and map it to the product local double cover. Triviality of \eqref{eq:central-symbol} in Lemma~\ref{lem:central-symbol}, makes the image independent of the lift and defines a homomorphic section, which is continuous by the local-section construction in \cite[Lemma~10.2 and Construction~10.3]{BrylinskiDeligne}.

Outside finitely many places, spread out the group, the extension, and the chosen base-change isomorphism over the integer rings. The integral splitting construction of \cite[\S\S10.5--10.7]{BrylinskiDeligne} identifies the resulting sections with the usual integral ones, and the quadratic symbol kills integral $K_2$ at the remaining good odd places. The local sections therefore form a continuous restricted-product splitting $s_G$.

Finally, lift $\gamma\in\G(k)$ once to the $K_2$--extension over $k$. Its base change to $E$ and its localizations give exactly the sections just constructed, and their adelic product is the canonical rational lift by the rational splitting and reciprocity construction in \cite[\S\S10.4--10.7]{BrylinskiDeligne}. This verifies rational compatibility.
\end{proof}

\section{The Borel coefficient of the complex-hyperbolic volume}\label{sec:test-vector}

\subsection{The normalized Borel functional}

 In this section we explicitly prove that the given harmonic four-cochain has nonzero evaluation at some test vector. To begin, Proposition~\ref{prop:residual} realizes the archimedean Joseph module in normalized Borel induction of parameter $-\eta$. Concretely, fix one of the complex places. For $u\in\MJoseph$ write $\hat u=u\otimes1^{\otimes(d-1)}\in\MJoseph^{\otimes d}$, with $u$ at the chosen place and the class $1\in\MJoseph$ of the identity at the others, and for $g\in F_4(\C)$ write $\hat g\in F_\infty$ for the element with component $g$ at the chosen place and trivial components elsewhere. Define
\[
\Psi(u)(g)=\bigl(\Tint(\hat u)\bigr)^{\Ng}(\hat g),
\]
where $\Tint$ is given by Proposition~\ref{prop:residual}. By that proposition, and the fact that right derivatives commute with the constant term, $\Psi$ is an intertwining map from $\MJoseph$ to the normalized Borel induction $I(-\eta)$. Let $\tau$ be evaluation at the identity in this realization, normalized by $\tau(1)=1$, that is, $\tau(u)=\Psi(u)(1)/c_0$ with $c_0$ the nonzero constant of Proposition~\ref{prop:residual}. When the place matters we write $\tau_v$, where $v$ is the real place of $k$ below the chosen complex place. Put
\begin{equation}\label{eq:lambda}
\lambda=\eta-\rho_U=(-\tfrac32,-1,-\tfrac12,0).
\end{equation}
The unnormalized Borel character is $-\lambda=\rho_U-\eta$. For the triangular decomposition $\fg=\fn_-\oplus\ft\oplus\fn_+$ defined by the positive roots of \eqref{eq:simple-roots} we extend $\lambda$ by zero on $\fn_-\oplus\fn_+$.

\begin{lemma}\label{lem:PBW-functional}
For $E_+\in\fn_+$, $E_-\in\fn_-$, $Z\in\ft$, and $u\in\MJoseph$,
\begin{equation}\label{eq:PBW-evaluation}
\tau(E_+u)=\tau(uE_-)=0,\qquad \tau(Zu)=\tau(uZ)=-\lambda(Z)\tau(u).
\end{equation}
These identities determine $\tau$ uniquely. If $X=X_-+X_t+X_+$ and $Y=Y_-+Y_t+Y_+$ with $X_\pm,Y_\pm\in\fn_\pm$ and $X_t,Y_t\in\ft$, then, writing $\tau(X\odot Y)$ for $\tau(\tfrac12(XY+YX))$,
\begin{equation}\label{eq:quadratic-evaluation}
\tau(X\odot Y)=\lambda(X_t)\lambda(Y_t)+\tfrac12\lambda\bigl([X_+,Y_-]+[Y_+,X_-]\bigr).
\end{equation}
\end{lemma}

\begin{proof}
Recall from Section~\ref{sec:local} that $X\in\fg$ acts on $\MJoseph$ by $\pi(X)=L_X-R_{\sigma X}$. The compact conjugation $\sigma$ exchanges the positive and negative root spaces, and the functions in $I(-\eta)$ are left invariant under the unipotent radical of the positive Borel subgroup, so
\begin{align*}
\tau(\pi(X)u)&=\tau(Xu)-\tau(u\sigma(X))=0,\\
\tau(\pi(iX)u)&=i\tau(Xu)+i\tau(u\sigma(X))=0,
\end{align*}
for every $X\in\fn_+$. Together they give the two annihilation identities. For $Z\in\ft$ with $\sigma Z=-Z$ the action is $L_Z+R_Z$, and for $\sigma Z=Z$ it is $L_Z-R_Z$. The torus acts on evaluation at the identity through the unnormalized character, which is trivial on the compact torus, and the complex absolute value doubles the exponent in the radial directions. Hence $\tau((L_Z+R_Z)u)=-2\lambda(Z)\tau(u)$ in the first case and $\tau((L_Z-R_Z)u)=0$ in the second. By complex linearity in $Z$ the left and right eigenvalues are both $-\lambda(Z)$, as in \eqref{eq:PBW-evaluation}.

Order PBW monomials as $\fn_+\ft\fn_-$. The annihilation identities kill the outside factors and the Cartan identity evaluates the remaining polynomial, which proves uniqueness. In degree two, $\tau(E_+E_-)=0$ and
\[
\tau(E_-E_+)=-\tau([E_+,E_-])=\lambda([E_+,E_-]),
\]
which gives \eqref{eq:quadratic-evaluation} by bilinearity. The functional factors through $\Jid$ because it comes from the induced realization, rather than from an independently prescribed functional on the enveloping algebra.
\end{proof}

For the map $\Tint$ of Proposition~\ref{prop:residual}, uniqueness in this lemma gives
\begin{equation}\label{eq:CT-factorization}
\bigl(\Tint(w_1\otimes\cdots\otimes w_d)\bigr)^{\Ng}(1)=c_0\prod_{v\mid\infty}\tau_v(w_v).
\end{equation}
Initially this is an identity on $K$--finite vectors. Both sides are continuous on smooth vectors, since on the left one integrates a smooth automorphic function over a compact unipotent quotient, so the identity extends to the smooth globalization. No uniqueness of a global period is being assumed.

\subsection{The bracket realization of the cochain}

Consider the $K$--equivariant map
\begin{align}\label{eq:bracket-map}
\mathcal B(x_1\wedge x_2\wedge x_3\wedge x_4)={}&[x_1,x_2]\odot[x_3,x_4]-[x_1,x_3]\odot[x_2,x_4]\notag\\
&+[x_1,x_4]\odot[x_2,x_3]\quad\in S^2\fk_\C.
\end{align}
Here the brackets are those of $\fg$, with $[\fp,\fp]\subset\fk_\C$. Under $\Spin(9)$,
\[
S^2(\mathfrak{so}(9))=\C\oplus V_{44}\oplus V_{126}\oplus V_{495},\qquad V_{495}=V_K(\mu).
\]
In the curvature-operator interpretation, the four summands are the scalar, traceless Ricci, alternating four-form, and Weyl-curvature summands. Let $P_W$ denote the last projection.

The composite of $P_W\mathcal B$ with symmetrization and the quotient to $\MJoseph$ is a $K$--map from $\bigwedge^4\fp$ to $\MJoseph$. To see that it is nonzero, order the four highest spin weights in \eqref{eq:highest-spin-weights} by their last two signs $++,+-,-+,--$. In \eqref{eq:bracket-map} only the last pairing has root sums, since the pairs $(++,--)$ and $(+-,-+)$ both sum to $\theta=e_1+e_2$. Both brackets are nonzero root brackets, so the result is a nonzero multiple of $E_\theta^2$, where $E_\theta$ spans the root space of $\theta$. This is a highest-weight vector of $V_{495}$, and its class in $\MJoseph$ is the highest-weight vector of $V_U(2\theta)$ in \eqref{eq:compact-types}, which is nonzero. Moreover,
\[
S^2\fg=\C\oplus V_U(2e_1)\oplus V_U(2\theta),\qquad \dim V_U(2e_1)=324,\quad \dim V_U(2\theta)=1053.
\]
The Joseph quadratic relations kill the $324$--dimensional summand and fix the scalar summand \cite[\S2]{ArakawaMoreau}. The $495$--dimensional $K$--type cannot occur in either of those summands and therefore survives in $V_U(2\theta)$. By multiplicity one the composite is one of the cochains of Proposition~\ref{prop:harmonic-cochain}, and from now on $\FCH$ denotes this composite.

\subsection{An exact coefficient}

Let $\beta_1=\alpha_4$ and $\beta_2=\alpha_3+\alpha_4$. In the standard real $\SU(2,1)$ the compact root is $\alpha_3=e_4$ and the noncompact roots are $\pm\beta_1,\pm\beta_2$. Thus a complexification of the oriented tangent volume is a nonzero scalar multiple of
\[
v_{\st}=E_{\beta_2}\wedge E_{\beta_1}\wedge E_{-\beta_2}\wedge E_{-\beta_1}.
\]
We identify the Lie algebra of $\Hg_{\st}$ with $\mathfrak{sl}(3,\C)$ so that $E_{e_4}$, $E_{\beta_1}$ and $E_{\beta_2}$ are the elementary matrices with entry $1$ in positions $(1,2)$, $(2,3)$ and $(1,3)$, and $E_{-\gamma}$ is the transpose of $E_\gamma$. Then $[E_\gamma,E_{-\gamma}]$ is the coroot $\gamma^\vee\in\ft$ for each of the three roots, the wedge $v_{\st}$ depends only on this normalization, and formula \eqref{eq:bracket-map} gives
\begin{equation}\label{eq:q-root}
Q:=\mathcal B(v_{\st})=E_{e_4}\odot E_{-e_4}-\beta_1^\vee\odot\beta_2^\vee\in S^2(\mathfrak{sl}(3,\C)).
\end{equation}
The elements $E_{\pm e_4}$, $\beta_1^\vee$ and $\beta_2^\vee$ lie in $\fk_\C=\mathfrak{so}(9,\C)$, so we may represent them in its $9\times9$ matrix model. In the rest of this section the imaginary unit is written $\mathrm i$, since $i$ is used as an index. Let $L_{ab}$ be the $9\times9$ skew matrix with entries $1$ in position $(a,b)$ and $-1$ in position $(b,a)$, let $e_1^*,\ldots,e_4^*$ be the basis of $\ft$ dual to $e_1,\ldots,e_4$, and choose the model so that
\[
J_i=L_{2i-1,2i},\qquad e_i^*=-\mathrm iJ_i\qquad(1\leq i\leq4).
\]
Then
\[
E_{e_4}=L_{79}+\mathrm iL_{89},\qquad E_{-e_4}=-L_{79}+\mathrm iL_{89},\qquad [E_{e_4},E_{-e_4}]=2e_4^*,
\]
and $\beta_1^\vee=e_1^*-e_2^*-e_3^*-e_4^*$, $\beta_2^\vee=e_1^*-e_2^*-e_3^*+e_4^*$. Consequently the symmetric tensor in \eqref{eq:q-root} is
\begin{equation}\label{eq:q-matrix}
Q=(J_1-J_2-J_3)^2-J_4^2-L_{79}^2-L_{89}^2,
\end{equation}
where we omit $\odot$ and products mean symmetric products, not products of $9\times9$ matrices. For a tensor in $S^2(\fg)$ we write $\tau$ of the tensor for $\tau$ of its symmetrization.

Let $\bigwedge^2\R^9$, identified with $\mathfrak{so}(9)$, carry the inner product for which the $36$ elements $L_{ab}$ with $a<b$ are orthonormal. A tensor $x\otimes y$ defines the operator $z\mapsto\langle y,z\rangle x$, so a tensor in $S^2(\bigwedge^2\R^9)$ is a symmetric operator $R$ with entries $R_{abcd}=\langle R(L_{ab}),L_{cd}\rangle$, antisymmetric within each pair. Its alternating component is
\[
A_{abcd}=\frac{R_{abcd}-R_{acbd}+R_{adbc}}{3},
\]
its Ricci contraction is $\ric_{ac}=\sum_bR_{abcb}$, and its traceless-Ricci component is
\[
C_{abcd}=\frac{\delta_{ac}\ric_{bd}+\delta_{bd}\ric_{ac}-\delta_{ad}\ric_{bc}-\delta_{bc}\ric_{ad}}{7},
\]
normalized so that the Ricci contraction of $C$ is $\ric$ when $\tr\ric=0$.

\begin{lemma}[Borel values of quadratic tensors]\label{lem:tau-table}
For $i<j$, set $a=2i-1$, $b=2i$, $c=2j-1$, $d=2j$, and write $\lambda_i=\lambda(e_i^*)$ for the coordinates of $\lambda$. With the long-root vectors
\begin{align*}
E_{e_i+e_j}&=\tfrac12\bigl(L_{ac}-L_{bd}+\mathrm i(L_{ad}+L_{bc})\bigr),\\
E_{e_i-e_j}&=\tfrac12\bigl(L_{ac}+L_{bd}+\mathrm i(L_{bc}-L_{ad})\bigr),
\end{align*}
the short-root vectors $E_{\pm e_i}=\pm L_{2i-1,9}+\mathrm iL_{2i,9}$, and negative long-root vectors equal to minus the complex conjugates, the functional $\tau$ satisfies
\begin{align*}
\tau(J_iJ_j)&=-\lambda_i\lambda_j,&\tau(J_i^2)&=-\lambda_i^2,\\
\tau(L_{ac}^2)=\tau(L_{ad}^2)=\tau(L_{bc}^2)=\tau(L_{bd}^2)&=-\lambda_i/2,\\
\tau(L_{ac}\odot L_{bd})&=\lambda_j/2,&\tau(L_{ad}\odot L_{bc})&=-\lambda_j/2,\\
\tau(L_{2i-1,9}^2)=\tau(L_{2i,9}^2)&=-\lambda_i/2.
\end{align*}
\end{lemma}

\begin{proof}
The brackets of the displayed positive-root vectors with their negatives are $e_i^*+e_j^*$ and $e_i^*-e_j^*$ respectively, and the short-root bracket is $[E_{e_i},E_{-e_i}]=2e_i^*$. Expressing each $L_{xy}$ and each $J_i$ through root vectors and Cartan elements and applying \eqref{eq:quadratic-evaluation} gives the table. Cartan invariance eliminates all terms of nonzero weight.
\end{proof}

\begin{proposition}[The Borel test vector]\label{prop:Borel-test}
With the preceding normalization,
\begin{equation}\label{eq:Borel-test}
\tau(\FCH(v_{\st}))=-\frac12.
\end{equation}
In particular, $\tau(\FCH(\vCH))\neq0$ for the real oriented unit volume $\vCH$ of the standard plane $\CH^2\subset\OH^2$.
\end{proposition}

\begin{proof}
For \eqref{eq:q-matrix} the Ricci contraction is
\[
\ric=\diag(1,1,1,1,1,1,-2,-2,-2),\qquad \tr\ric=0,
\]
so the Weyl-curvature component of $Q$ is
\begin{equation}\label{eq:Weyl-projection}
Q_W=P_W(Q)=Q-A-C.
\end{equation}
Lemma~\ref{lem:tau-table} and \eqref{eq:q-matrix} give
\[
\tau(Q)=-(\lambda_1-\lambda_2-\lambda_3)^2+\lambda_4^2+\lambda_4=0.
\]
The alternating projection gives
\[
\tau(A)=\frac23\bigl(\lambda_2(\lambda_1+1)+\lambda_3(\lambda_1+1)-\lambda_3(\lambda_2+1)\bigr)=\frac12,
\]
and
\[
\tau(C)=-\frac{2\lambda_1^2+2\lambda_2^2+2\lambda_3^2-4\lambda_4^2+5\lambda_1+\lambda_2-3\lambda_3-4\lambda_4}{7}=0.
\]
Thus $\tau(Q_W)=0-1/2-0=-1/2$, which is \eqref{eq:Borel-test} by the bracket realization of $\FCH$. Passing from $v_{\st}$ to the real unit volume multiplies the result by a nonzero scalar.
\end{proof}

The exact value $-1/2$ depends on the stated normalization, but its nonvanishing does not. Notice that the \emph{unprojected} tensor $Q$ has Borel value zero, so the projection to the cohomological $495$--dimensional summand is essential for the nonvanishing.

\section{A nonzero ordinary period for the prescribed subgroup}\label{sec:period}
In this section we prove the nonvanishing of the period integral associated to a specific cochain, which will allow us later on to conclude the nonvanishing of the immersed fundamental class. 
\subsection{Keeping the geometric coefficient in the constant term}

Fix the first-type cycle datum $(k,E,\G,\Hg,Y)$ throughout this section. Choose $t_v$ as in Lemma~\ref{lem:approximation}, and let $r\in\Fg(E)$ be as in that lemma, with the approximation specified below. At $v_0$ transport the cochain of Proposition~\ref{prop:harmonic-cochain} to the actual pair by $t_{v_0}^{-1}$. At every other real place use $\PiMin(t_v^{-1})1$, which is invariant under the actual compact group $\G(k_v)$. Their tensor product defines
\[
F_{\mathrm{act}}\in\Hom_{K_\infty}\Bigl(\textstyle\bigwedge^4\fp_{\mathrm{act}},(\PiMin^{\otimes d})^\infty\Bigr),\qquad K_\infty=K_{v_0}\times\prod_{v\neq v_0}\G(k_v),
\]
with $dF_{\mathrm{act}}=d^*F_{\mathrm{act}}=0$, where $K_{v_0}=t_{v_0}^{-1}Kt_{v_0}$ is a maximal compact subgroup of $\G(k_{v_0})$ whose fixed point in $X$ lies on $Y$, and $\fp_{\mathrm{act}}$ is the complexified tangent space of $X$ at that point. Concretely,
\[
F_{\mathrm{act}}(x)=\PiMin(t_{v_0}^{-1})\FCH\bigl((\textstyle\bigwedge^4\Ad(t_{v_0}))x\bigr)\otimes\bigotimes_{v\neq v_0}\PiMin(t_v^{-1})1,\qquad x\in\textstyle\bigwedge^4\fp_{\mathrm{act}}.
\]
The tangent exterior power is at the distinguished place only. Let $\xi_H$ be the actual oriented unit four-volume of $Y$ and put $w_\infty=F_{\mathrm{act}}(\xi_H)=\bigotimes_vw_v$. Up to a fixed nonzero orientation and volume factor,
\[
w_{v_0}=\PiMin(t_{v_0}^{-1})\FCH(v_{\st}),\qquad w_v=\PiMin(t_v^{-1})1\quad(v\neq v_0).
\]
The map $\Tint$, the constant $c_0$ and the functionals $\tau_v$ do not depend on $r$. The orbit maps of smooth vectors are continuous for the smooth topology, and $\tau_v$ is continuous on smooth vectors. By Proposition~\ref{prop:Borel-test} and Lemma~\ref{lem:approximation}, we therefore have
\begin{equation}\label{eq:actual-functional}
\tau_v(\PiMin(r_v)w_v)\neq0\qquad(v\mid\infty).
\end{equation}
We keep track of the finite part of $r$ explicitly. In \eqref{eq:cover-product} write its canonical rational lift as $\widetilde r=(r_\infty,\widetilde r_f)$. For the map $\Tint$ of Proposition~\ref{prop:residual}, define the automorphic cochain
\begin{equation}\label{eq:automorphic-cochain}
\mathcal F=R(\widetilde r_f^{-1})\,\Tint\circ F_{\mathrm{act}},\qquad \varphi=\mathcal F(\xi_H),
\end{equation}
with the convention $R(g)f(x)=f(xg)$. Hence $R(\widetilde r)\varphi=\Tint(\PiMin^{\otimes d}(r_\infty)w_\infty)$, and \eqref{eq:CT-factorization} and \eqref{eq:actual-functional} give
\begin{equation}\label{eq:nonzero-Borel}
\bigl(R(\widetilde r)\varphi\bigr)^{\Ng}(1)=c_0\prod_{v\mid\infty}\tau_v(\PiMin(r_v)w_v)=:c_1\neq0.
\end{equation}
Thus no nonzero constant term is lost in an arbitrary choice of a global constituent or of finite data.

\subsection{The invariant mixed constant term}

Put $\Vg=r^{-1}\Vg_{\st}r$. This is an $E$--rational unipotent group normalized by the \emph{actual} $\Hg_E$. The splitting $s_G$ of Lemma~\ref{lem:quadratic-splitting}, restricted to $\Hg(\A_k)$, and the splitting obtained by rational conjugation to the short $\SL(3)$ can differ by a continuous character
\[
\chi\colon\Hg(\A_k)\longrightarrow\{\pm1\}.
\]
Both agree on $\Hg(k)$. The character is trivial at infinity because all the real groups $\Hg(k_v)$ are connected, so $\chi$ factors through a character $\chi_f$ of $\Hg(\A_{k,f})$. Therefore $H_\chi:=\ker\chi$ is open of index at most two, contains $\Hg(k)$ and $H_\infty=\Hg(k\otimes_\Q\R)$, and has compact quotient $[H_\chi]=\Hg(k)\backslash H_\chi$. Note that compactness follows from the $k$--anisotropy of $\Hg$ and \cite[Theorem~5.6(ii)]{BorelAdeles}. On this subgroup the splittings agree. Rational automorphy and Proposition~\ref{prop:short-CT} give
\begin{equation}\label{eq:constant-mixed-period}
\varphi^{\Vg}(h)=\bigl(R(\widetilde r)\varphi\bigr)^{\Vg_{\st}}(rhr^{-1})=\bigl(R(\widetilde r)\varphi\bigr)^{\Ng}(1)=c_1\neq0,\qquad h\in H_\chi.
\end{equation}
The change of variables uses the canonical unipotent and rational splittings and transports the quotient probability measure. We do not need $\chi$ to be trivial on the whole adelic group.

\subsection{Finite-unipotent averaging}

\begin{lemma}[Averaging over exhausting compact open subgroups]\label{lem:unipotent-averaging}
Let $[V]=\Vg(E)\backslash\Vg(\A_E)$ and let $V_n<\Vg(\A_{E,f})$ be compact open subgroups increasing to the entire finite-adelic group, with probability Haar measures. Then the right $\Vg(\A_{E,f})$--invariant probability measure on $[V]$ is unique, and for every continuous automorphic $\varphi$ and every $h\in H_\chi$,
\begin{equation}\label{eq:pointwise-average}
\int_{V_n}\varphi(hu)\,du\longrightarrow\varphi^{\Vg}(h).
\end{equation}
\end{lemma}

\begin{proof}
The quotient $[V]$ is compact by \cite[Theorem~5.6(ii)]{BorelAdeles}. Lift a right-invariant probability measure on $[V]$ to a left-$\Vg(E)$--invariant Radon measure on $\Vg(E\otimes_\Q\R)\times\Vg(\A_{E,f})$. Right invariance in the second factor makes this measure the product of an archimedean measure with finite-adelic Haar measure. Left invariance under $\Vg(E)$ then makes the archimedean measure invariant under the dense archimedean projection of $\Vg(E)$, hence Haar as well (density follows from weak approximation in unipotent coordinates). Unipotent groups are unimodular, so normalizing on $[V]$ gives its unique Haar probability measure.

For fixed $h\in H_\chi$, the function $f_h([v])=\varphi(vh)$ is well defined and continuous on $[V]$. Because $h$ normalizes $\Vg$, the integral $\int_{V_n}\varphi(hu)\,du$ is the orbit average of $f_h$ along $h_fV_nh_f^{-1}$ at the identity coset, where $h_f$ is the finite-adelic component of $h$. Here the conjugate by $s_G(h)$ of the canonical lift of $u$ is the canonical lift of $h_fuh_f^{-1}$, since the splitting over the uniquely $2$--divisible group $\Vg(\A_E)$ is unique. These conjugated compact subgroups again increase to the entire finite-adelic group. Any weak limit of the orbit measures is invariant under the entire finite-adelic unipotent group, since each fixed group element belongs to every sufficiently large subgroup. Uniqueness of the invariant probability measure yields \eqref{eq:pointwise-average}. This reasoning does not require conjugation by $h$ to preserve $\Vg(E)$.
\end{proof}

\begin{lemma}[From a constant term to an ordinary period]\label{lem:averaging}
Let $\varphi$ be the coefficient in \eqref{eq:automorphic-cochain}. There exists $u\in\Vg(\A_{E,f})$, with canonical lift $\widetilde u$, such that
\begin{equation}\label{eq:ordinary-period}
\int_{[H_\chi]}\varphi(h\widetilde u)\,dh\neq0.
\end{equation}
\end{lemma}

\begin{proof}
For an explicit exhausting sequence, embed $\Vg$ over $E$ into the upper unitriangular group $\Ug_m$, put $D_n=\diag(1,n!,\ldots,(n!)^{m-1})$, and take
\[
V_n=\Vg(\A_{E,f})\cap D_n\Ug_m(\widehat{\mathcal O}_E)D_n^{-1}.
\]
The allowed denominators in an entry $(i,j)$ divide $(n!)^{j-i}$, so these compact open subgroups are increasing and exhaust all finite-adelic unipotent points.

There is a uniform bound permitting integration over $[H_\chi]$. Choose compact sets surjecting onto $[H_\chi]$ and $[V]$. Rewrite $hu=(huh^{-1})h$ and reduce its first factor modulo $\Vg(E)$. Automorphy bounds every value by the supremum of $|\varphi|$ on the product of those two compact sets. Dominated convergence with Lemma~\ref{lem:unipotent-averaging}, followed by \eqref{eq:constant-mixed-period}, gives
\begin{equation}\label{eq:averaging-limit}
\lim_n\int_{V_n}\left(\int_{[H_\chi]}\varphi(hu)\,dh\right)du=\int_{[H_\chi]}\varphi^{\Vg}(h)\,dh=c_1\vol([H_\chi])\neq0.
\end{equation}
The iterated integral is legitimate by the same compact bound. Hence for some $n$ the average of ordinary periods is nonzero, and at least one $u\in V_n$ has nonzero period.
\end{proof}

Only finite variables have been translated. Thus
\begin{equation}\label{eq:translated-cochain}
\mathcal F_u=R(\widetilde u)\mathcal F,\qquad \varphi_u=\mathcal F_u(\xi_H)
\end{equation}
still satisfies $d\mathcal F_u=d^*\mathcal F_u=0$ and retains the same subgroup, maximal compact, and oriented tangent volume. A nonzero invariant constant term therefore forces a nonzero ordinary period of a finite translate of the same geometric coefficient.

\section{Geometric descent and nonbounding lifts}\label{sec:descent}

\subsection{A nonzero period on the fixed rational plane}

\begin{lemma}[Component lattices and the descended form]\label{lem:component-lattices}
Let $\mathcal F_u$ and $\varphi_u$ be as in \eqref{eq:translated-cochain}. There exists a compact open subgroup $K_f<\G(\A_{k,f})$ fixing every coefficient of $\mathcal F_u$, with $K_{H,f}=K_f\cap\Hg(\A_{k,f})\subset\ker\chi_f$, and finitely many representatives $a$ of $\Hg(k)\backslash H_\chi/(H_\infty K_{H,f})$ with trivial archimedean component, such that the groups
\begin{equation}\label{eq:component-lattices}
\Delta_a=\G(k)\cap aK_fa^{-1},\qquad \Lambda_a=\Hg(k)\cap aK_{H,f}a^{-1}=\Delta_a\cap\Hg(k)
\end{equation}
are torsion-free cocompact arithmetic groups, $M_a=\Delta_a\backslash X$ is a Cayley-hyperbolic manifold, and the cochain
\[
\xi\longmapsto\bigl[g_\infty\longmapsto\mathcal F_u(\xi)(g_\infty s_G(a))\bigr]
\]
descends to a harmonic complex four-form $\omega_a$ on $M_a$ with trivial coefficients.
\end{lemma}

\begin{proof}
The coefficient space of $\mathcal F_u$ is finite-dimensional and has a common open stabilizer in the finite-adelic cover, so through the continuous splitting $s_G$ there is a compact open $K_f$ fixing every coefficient, which we shrink until $K_{H,f}\subset\ker\chi_f$. We can require torsion-freeness by taking $K_f$, at one finite place, inside a sufficiently deep torsion-free principal congruence subgroup of a faithful matrix group. Every conjugate of that local subgroup is torsion-free, so a torsion element of $\Delta_a$ is the identity at this place and hence globally. Compactness of $[H_\chi]$ gives finitely many double cosets, and representatives $a$ with trivial archimedean component exist. In \eqref{eq:component-lattices} the intersections use finite components of rational points, and the last equality holds because $a\in\Hg(\A_{k,f})$. Both arithmetic quotients are compact by anisotropy and \cite[Theorem~5.6(ii)]{BorelAdeles}. Projection of $\Delta_a$ to the distinguished real factor is discrete, since the other real factors are compact, and injective, since a rational matrix equal to the identity at one embedding is the identity. Thus $M_a$ is a Cayley-hyperbolic manifold.

Rational compatibility of $s_G$, automorphy, and $K_f$--invariance give invariance of the displayed cochain under $\Delta_a$, so it descends to $\Delta_a\backslash G_\infty/K_\infty$. The compact real factors act trivially on the cochain, so it is a trivial-coefficient four-form on $M_a$, not a form with a local system. For harmonicity, the relative-cochain operators for the symmetric pair, in an orthonormal basis $P_j$ of the real tangent space, are
\[
d=\sum_jdR(P_j)\otimes\epsilon_j,\qquad d^*=-\sum_jdR(P_j)\otimes\iota_j,
\]
with $\epsilon_j$ and $\iota_j$ exterior multiplication and contraction and $dR$ the derivative of right translation. The bracket terms have zero projection to the tangent space. Restriction to $G_\infty$ at the fixed finite component commutes with its right action and therefore with both operators, so $d\mathcal F_u=d^*\mathcal F_u=0$ descends to the compact quotient. 
\end{proof}

\begin{proposition}\label{prop:fixed-plane-period}
For each first-type cycle datum $(k,E,\G,\Hg,Y)$ there exists a torsion-free cocompact arithmetic subgroup $\Delta_a<\G(k)$ and a closed complex-valued four-form $\omega_a$ on $M_a=\Delta_a\backslash X$ such that, with $\Lambda_a=\Delta_a\cap\Hg(k)$ and $N_a=\Lambda_a\backslash Y$, the totally geodesic immersion $i_a\colon N_a\to M_a$ satisfies
\begin{equation}\label{eq:geometric-period}
P_a:=\int_{N_a}i_a^*\omega_a\neq0.
\end{equation}
In particular $(i_a)_*[N_a]\neq0$ in $H_4(M_a,\Q)$. The subgroup $\Hg$ and plane $Y$ are the prescribed ones.
\end{proposition}

\begin{proof}
Use $\mathcal F_u$ and $\varphi_u$ from \eqref{eq:translated-cochain}, whose ordinary period is nonzero by Lemma~\ref{lem:averaging}, and the data of Lemma~\ref{lem:component-lattices}. Let $K_H=H_\infty\cap K_\infty$. Since $\xi_H$ is the oriented unit volume of the fixed plane, the coefficient of the pullback of the complex harmonic form $\omega_a$ to $N_a$ is
\[
\psi_a(h_\infty)=\varphi_u(h_\infty s_G(a))=\varphi(h_\infty s_G(a)\widetilde u),\qquad h_\infty\in H_\infty.
\]
Normalize Haar measure on $K_H$ to have mass one and use the resulting Riemannian measure on $Y$. Then
\begin{equation}\label{eq:component-integral}
\int_{N_a}i_a^*\omega_a=\int_{N_a}\psi_a\,d\vol_Y.
\end{equation}
The finite translation $s_G(a)\widetilde u$ is retained in each geometric coefficient, and it is not replaced by the identity. Summing the adelic period over the finitely many components gives
\begin{equation}\label{eq:period-disintegration}
0\neq\int_{[H_\chi]}\varphi_u(h)\,dh=\sum_ac_a\int_{N_a}i_a^*\omega_a,\qquad c_a>0,
\end{equation}
where the $c_a$ are the finite-level Haar weights. At least one integral is nonzero, proving \eqref{eq:geometric-period}. The integral fundamental class of $N_a$ then has nonzero image in complex homology, hence in rational homology. All components were formed using the same subgroup $\Hg$ and the same archimedean plane $Y$.
\end{proof}

The nonzero cycle in Proposition~\ref{prop:fixed-plane-period} occurs at an ordinary congruence level, since its ambient group is exactly $\G(k)\cap aK_fa^{-1}$. In particular, its Poincar\'e dual supplies a nonzero vector in congruence cohomology, before any intersection with a possibly noncongruence lattice. This will be used in Section~\ref{sec:growth}.

\subsection{A common cover with a prescribed surface}

\begin{lemma}[Deck transitivity and persistence in further covers]\label{lem:persistence}
Let $p\colon M_\Delta\to M$ be a finite normal cover of closed Cayley-hyperbolic manifolds with $\Delta\triangleleft\Gamma$, let $i\colon N\to M$ be an immersion of a connected closed oriented four-manifold, and suppose the based component $i'\colon N'\to M_\Delta$ of $N\times_MM_\Delta$ has $i'_*[N']\neq0$ in $H_4(M_\Delta,\Q)$. Then every connected component of $N\times_MM_\Delta$ has nonzero class, and for every further connected finite cover $\widehat M\to M_\Delta$ every component of the pullback of $N$ to $\widehat M$ has nonzero class.
\end{lemma}

\begin{proof}
Because $\Delta$ is normal, the deck group $\Gamma/\Delta$ acts transitively on the components of the pullback. Every component covers $N$ and meets a chosen fiber, and the deck group is transitive on that fiber. Deck transformations preserve the induced orientations and act invertibly on ambient homology, so every component class is nonzero.

Let $\widehat p\colon\widehat M\to M_\Delta$ be a further connected finite cover. Each component $\widehat N$ of the new pullback covers one of the previous components $N_b$ with positive degree. If $\omega$ is a closed form detecting $N_b$, then
\[
\int_{\widehat N}\widehat i^{\,*}\widehat p^{\,*}\omega=\deg(\widehat N\to N_b)\int_{N_b}i_b^*\omega\neq0.
\]
Thus every further component is nonzero, not merely their total sum.
\end{proof}

Now we are ready to give the proof of Theorem~\ref{thm:prescribed}.
\begin{proof}[Proof of Theorem~\ref{thm:prescribed}]
First suppose the prescribed immersion has the rational description
\[
i\colon N=\Lambda\backslash Y\longrightarrow M=\Gamma\backslash X,\qquad \Lambda\leq_f\Gamma\cap\Hg(k),
\]
of Definition~\ref{def:first-type}. Apply Proposition~\ref{prop:fixed-plane-period} to this fixed $\Hg$ and $Y$, obtaining $\Delta_a$, $\Lambda_a$, and $\omega_a$ with period $P_a\neq0$. As arithmetic subgroups of the same $\G(k)$, $\Gamma$ and $\Delta_a$ are commensurable. Set
\begin{equation}\label{eq:normal-core}
\Delta=\core_\Gamma(\Gamma_*\cap\Delta_a)=\bigcap_{\gamma\in\Gamma}\gamma(\Gamma_*\cap\Delta_a)\gamma^{-1}.
\end{equation}
Only finitely many distinct conjugates occur, so $\Delta$ is finite-index normal in $\Gamma$, is contained in $\Gamma_*$, and has finite index in $\Delta_a$.

Let $\Lambda'=\Lambda\cap\Delta$ and $N'=\Lambda'\backslash Y$. This group has finite index both in $\Lambda$ and in $\Lambda_a$. For the latter, $\Delta\cap\Hg(k)$ has finite index in $\Delta_a\cap\Hg(k)=\Lambda_a$, and its intersection with the finite-index subgroup $\Lambda<\Gamma\cap\Hg(k)$ is exactly $\Lambda'$. There are therefore orientation-preserving finite coverings $p'\colon N'\to N$, $p'_a\colon N'\to N_a$, and ambient coverings $p\colon M_\Delta\to M$, $p_a\colon M_\Delta\to M_a$. The induced immersion $i'\colon N'\to M_\Delta$ satisfies $pi'=ip'$ and $p_ai'=i_ap'_a$. These identities use the identity maps on the fixed universal covers. Note that they would not follow from an auxiliary nonzero cycle on an unrelated plane. The new ambient form $\omega=p_a^*\omega_a$ has period
\begin{equation}\label{eq:cover-period}
\int_{N'}i'^*\omega=[\Lambda_a:\Lambda']\int_{N_a}i_a^*\omega_a=[\Lambda_a:\Lambda']P_a\neq0.
\end{equation}
Hence $i'_*[N']$ is nonzero in rational homology. The components of $N\times_MM_\Delta=\Lambda\backslash(Y\times\Gamma/\Delta)$ correspond to the double cosets in $\Lambda\backslash\Gamma/\Delta$, and the component of the trivial coset is $i'$, the based component. Lemma~\ref{lem:persistence} gives the remaining components and all further covers.

In general, Definition~\ref{def:first-type} provides a finite covering $\Lambda\backslash Y\to N$ whose composite with $i$ has the form just treated. Every component of the pullback of $N$ to $M_\Delta$ is covered by a component of the pullback of $\Lambda\backslash Y$. The class of the latter is nonzero and is a positive integer multiple of the class of the former, so every component of $N\times_MM_\Delta$ has nonzero class, and Lemma~\ref{lem:persistence} gives the persistence in further covers.

Finally, for a finite collection of prescribed surfaces, intersect the finite-index normal subgroups obtained for the individual surfaces. Lemma~\ref{lem:persistence} gives the required simultaneous nonvanishing. Nothing in this argument asserts linear independence of the resulting classes.
\end{proof}

Theorem \ref{thm:main} now follows directly. 

\begin{proof}[Proof of Theorem~\ref{thm:main}]
Choose a torsion-free finite-index subgroup $\Gamma'$ of $\Gamma$ inside the prescribed finite-index subgroup. Proposition~\ref{prop:arithmetic-existence} supplies a compact first-type surface in $M_{\Gamma'}$, and Theorem~\ref{thm:prescribed} supplies a finite cover of $M_{\Gamma'}$ in which its pullback components are nonzero. Take the normal core in the original $\Gamma$ of the corresponding subgroup and apply Lemma~\ref{lem:persistence} once more. This gives a nonzero complex-hyperbolic four-cycle in a torsion-free finite normal cover of the original orbifold.
\end{proof}

\section{Quantitative growth in normal covers}\label{sec:growth}

In this section, we will prove the quantitative growth bounds in Theorem \ref{thm:growth}. We first establish a local dimension estimate and then apply it to the space generated by the Poincar\'e dual of a nonzero surface class. Only ordinary automorphic forms on $\G(\A_k)$ occur in this section. The metaplectic construction has already supplied a nonzero class at a congruence level through Proposition~\ref{prop:fixed-plane-period}.

\subsection{A nontrivial first congruence type}

Let $F$ be a nonarchimedean local field of characteristic zero, with integer ring $\mathcal O$, uniformizer $\varpi$, and residue field $\F_q$. In this subsection and the next, let
\[
G_F=F_4(F),\qquad K_{\mathcal O}=F_4(\mathcal O),\qquad K_{\mathcal O}(m)=\ker\bigl(K_{\mathcal O}\to F_4(\mathcal O/\varpi^m)\bigr)
\]
for the split Chevalley group scheme. For a root $\alpha$ we write $x_\alpha\colon F\to \Ug_\alpha(F)$ for the Chevalley parametrization of the root subgroup and $\alpha^\vee\colon F^\times\to G_F$ for the coroot cocharacter, and for $a\in\mathcal O$ we write $\bar a$ for its image in $\F_q$. The group $K_{\mathcal O}(m)$ is the \textbf{principal congruence subgroup of depth $m$}.

\begin{lemma}\label{lem:first-congruence-type}
Let $\rho$ be a continuous unitary representation of $G_F$ with $\rho^{G_F}=0$ and $\rho^{K_{\mathcal O}}\neq0$. Then the representation of $F_4(\F_q)$ on $\rho^{K_{\mathcal O}(1)}$ contains both the trivial representation and a nontrivial irreducible representation. If the residue characteristic is at least five, every nontrivial irreducible constituent is a faithful representation of $F_4(\F_q)$.
\end{lemma}

\begin{proof}
Let $I$ be the standard Iwahori subgroup, so that $K_{\mathcal O}(1)\subset I\subset K_{\mathcal O}$, and normalize $\vol(I)=1$. Let $s_1,\ldots,s_4$ be the reflections in the simple roots \eqref{eq:simple-roots}, let $s_0$ be the affine reflection attached to the highest root $\theta=e_1+e_2$, and let $\dot s_i\in G_F$ represent $s_i$. Define the simple affine Hecke operators $T_0,\ldots,T_4$ on $\rho^I$ by
\[
T_iz=\int_{I\dot s_iI}\rho(g)z\,dg.
\]
They satisfy $(T_i-q)(T_i+1)=0$ and the Coxeter braid relations \cite[Proposition~3.4 and Theorem~3.5]{IwahoriMatsumoto}. Suppose $K_{\mathcal O}$ acted trivially on $\rho^{K_{\mathcal O}(1)}$. Then $\rho^I=\rho^{K_{\mathcal O}(1)}=\rho^{K_{\mathcal O}}$, and $T_i=q\,\mathrm{id}$ for $1\leq i\leq4$. In the extended Dynkin diagram the affine node is joined to $\alpha_1=e_2-e_3$ by a single edge, so $T_0T_1T_0=T_1T_0T_1$. The quadratic relation makes $T_0$ invertible, and the braid relation implies $T_0=q\,\mathrm{id}$.

Each minimal parahoric subgroup containing $I$ is a disjoint union $I\sqcup I\dot s_iI$, so its averaging projection is $(1+T_i)/(q+1)$ on $\rho^I$. As $T_i = q\,\mathrm{id}$, every vector in this space is fixed by all those parahorics. They generate $G_F$, since its affine Bruhat decomposition has no additional length-zero factor, the cocharacter and coroot lattices of $F_4$ being equal. This contradicts $\rho^{G_F}=0$.

Thus $K_{\mathcal O}$ acts nontrivially on $\rho^{K_{\mathcal O}(1)}$. A unitary representation of a finite group is the Hilbert sum of its isotypic components, so there is a nontrivial irreducible constituent, in addition to the given $K_{\mathcal O}$--fixed line. For residue characteristic at least five, $F_4(\F_q)$ is centerless and simple \cite[\S4, Theorem~5]{Steinberg}, so the kernel of a nontrivial irreducible constituent is trivial.
\end{proof}

\subsection{The highest-root Heisenberg estimate}

Put $R_m=\mathcal O/\varpi^m\mathcal O$ and grade the roots by the highest coroot $\theta^\vee$. There are fourteen grade-one roots and one grade-two root, namely $\theta$. The grade-one roots form seven complementary pairs
\begin{align*}
&\bigl(\tfrac12(e_1+e_2+e_3-e_4), \tfrac12(e_1+e_2-e_3+e_4)\bigr), \qquad \bigl(\tfrac12(e_1+e_2+e_3+e_4),\tfrac12(e_1+e_2-e_3-e_4)\bigr), \\
& (e_1,e_2), \qquad (e_1+e_j,e_2-e_j),\ (e_1-e_j,e_2+e_j)\quad(j=3,4).
\end{align*}
Their Chevalley commutator constants have absolute value two in the first three pairs, which consist of short roots, and one in the last four, which consist of long roots, by the root-string formula $|N_{\alpha,\delta}|=1+\max\{n:\delta-n\alpha\text{ is a root}\}$ \cite[\S1, Theorem~1, and \S3, Lemma~15]{Steinberg}. All other brackets among grade-one root spaces vanish. Let $\mathcal N(R_m)$ be the subgroup of $F_4(R_m)$ generated by the root groups of these fourteen roots and $\Ug_\theta(R_m)$. Suppose the residue characteristic is at least five, so that all seven displayed constants are units. Then the alternating commutator pairing on the quotient by $\Ug_\theta(R_m)$ is perfect over $R_m$, and $\mathcal N(R_m)$ is a two-step Heisenberg group with
\[
Z(\mathcal N(R_m))=\Ug_\theta(R_m),\qquad \mathcal N(R_m)/Z(\mathcal N(R_m))\cong R_m^{14}.
\]
A character $\chi$ of $\Ug_\theta(R_m)\cong R_m$ is called \textbf{primitive} if it is nontrivial on $\varpi^{m-1}R_m$.

\begin{lemma}[Representations of the Heisenberg group with primitive central character]\label{lem:heisenberg-reps}
Suppose the residue characteristic is at least five and let $\chi$ be a primitive character of $Z(\mathcal N(R_m))$. Then every irreducible representation of $\mathcal N(R_m)$ with central character $\chi$ has dimension $q^{7m}$, and there is exactly one such representation. There are $(q-1)q^{m-1}$ primitive characters, permuted transitively by $R_m^\times$.
\end{lemma}

\begin{proof}
The pairing $(x,y)\mapsto\chi([x,y])$ on $R_m^{14}$ is nondegenerate. Over a possibly ramified local field, a primitive additive character identifies $R_m$ with its character group by $a\mapsto(x\mapsto\chi(ax))$. The kernel is zero, since every nonzero ideal contains $\varpi^{m-1}R_m$, and cardinalities give surjectivity. A free Lagrangian of rank seven in the displayed symplectic decomposition lifts to an abelian subgroup of $\mathcal N(R_m)$ containing its center. Extend $\chi$ to this subgroup and induce. Nondegeneracy makes the induced representation irreducible of dimension $q^{7m}$, since its distinct conjugate characters on the Lagrangian subgroup show that its inertia group is exactly that subgroup. All extensions give the same induced representation, and every irreducible representation with central character $\chi$ is obtained in this way. The count of primitive characters is clear, and multiplication by $R_m^\times$ permutes them transitively.
\end{proof}

\begin{proposition}[Odd-depth growth]\label{prop:local-growth}
Suppose the residue characteristic is at least five. Every continuous unitary representation $\rho$ of $G_F$ with $\rho^{G_F}=0$ and $\rho^{K_{\mathcal O}}\neq0$ satisfies
\begin{equation}\label{eq:local-growth}
\dim_\C\rho^{K_{\mathcal O}(m)}\geq1+(q-1)q^{8m-1}\qquad(m\geq1\text{ odd}).
\end{equation}
The statement does not require irreducibility or admissibility.
\end{proposition}

\begin{proof}
Fix an odd $m$. Lemma~\ref{lem:first-congruence-type} gives a faithful nontrivial $F_4(\F_q)$--constituent in $\rho^{K_{\mathcal O}(1)}$. Its restriction to the highest-root group $\Ug_\theta(\F_q)$ has a nontrivial character. Choose a nonzero vector $z$ in such a character space, so that
\begin{equation}\label{eq:initial-root-character}
\rho(x_\theta(a))z=\psi(\bar a)z\qquad(a\in\mathcal O)
\end{equation}
for a nontrivial additive character $\psi$ of $\F_q$. Write $m=2n-1$, set $t=\theta^\vee(\varpi^{n-1})$, and put $z'=\rho(t)z$. Every root satisfies $|\langle\alpha,\theta^\vee\rangle|\leq2$, so the integral big-cell decomposition of a principal congruence subgroup gives $t^{-1}K_{\mathcal O}(m)t\subset K_{\mathcal O}(1)$. A root coordinate of valuation at least $m$ acquires valuation at least $m-2(n-1)=1$, and the congruence torus is unchanged. Thus $z'\in\rho^{K_{\mathcal O}(m)}$, and \eqref{eq:initial-root-character} gives
\begin{equation}\label{eq:primitive-root-character}
\rho(x_\theta(\varpi^{m-1}a))z'=\rho(x_\theta(\varpi^{m-1}a)t)z=\rho(tx_\theta(a))z=\psi(\bar a)z'.
\end{equation}
Since $K_{\mathcal O}(m)$ is normal in $K_{\mathcal O}$, the group $\mathcal N(R_m)$ acts on $\rho^{K_{\mathcal O}(m)}$, and by \eqref{eq:primitive-root-character} every character of its center that occurs in the span of the translates of $z'$ is nontrivial on $\varpi^{m-1}R_m$. Hence at least one primitive character of $Z(\mathcal N(R_m))$ occurs in $\rho^{K_{\mathcal O}(m)}$. By Lemma~\ref{lem:heisenberg-reps}, every nonzero primitive $\chi$--block has dimension at least $q^{7m}$. Since $\langle\theta,(e_1+e_3)^\vee\rangle=1$, the image of $\mathcal O^\times$ under the coroot $(e_1+e_3)^\vee$ lies in $K_{\mathcal O}$, normalizes $\mathcal N(R_m)$, and permutes the primitive character blocks transitively. They all occur in $\rho^{K_{\mathcal O}(m)}$, and their total dimension is at least $(q-1)q^{m-1}q^{7m}=(q-1)q^{8m-1}$. The original $K_{\mathcal O}$--fixed line has trivial central character and is independent of these blocks. This proves \eqref{eq:local-growth}.
\end{proof}

\subsection{A normal tower with controlled index}

We return to the arithmetic group $\G/k$. Recall that $\Gamma\subset\G(k)$ by Lemma~\ref{lem:lattice-rational}. The following lemma ensures normality in the original lattice without taking a new normal core at each depth.

\begin{lemma}\label{lem:rational-normal-tower}
Let $K_f<\G(\A_{k,f})$ be a compact open subgroup such that $\Omega=\G(k)\cap K_f$ is a torsion-free congruence subgroup in the commensurability class of $\Gamma$. Choose $\Delta_0\triangleleft_f\Gamma$ contained in $\Gamma\cap\Omega$, and put $\ell=[\Gamma:\Delta_0]$. There is a finite place $v$ of $k$ of residue characteristic at least five for which
\[
K_f=K^vK_v,\qquad K_v\cong F_4(\mathcal O_v),\qquad \Gamma_v\subset K_v,
\]
where $K^v$ is a compact open subgroup of $\G(\A_{k,f}^v)$, the finite adeles with the $v$--component removed, and $K_v<\G(k_v)\cong F_4(k_v)$ is the hyperspecial subgroup of a split Chevalley model. With $q=|\F_v|$, $K_v(m)$ the principal congruence subgroup of depth $m$ in $K_v$, and
\begin{equation}\label{eq:normal-depth-groups}
\Omega(m)=\G(k)\cap K^vK_v(m),\qquad \Delta(m)=\Delta_0\cap\Omega(m),
\end{equation}
one has $\Delta(m)\triangleleft\Gamma$, $\bigcap_m\Delta(m)=\{1\}$, and
\begin{equation}\label{eq:normal-index}
[\Gamma:\Delta(m)]\leq\ell[K_v:K_v(m)]<\ell q^{52m}\qquad(m\geq1).
\end{equation}
Moreover $\Delta(m)$ has finite index in $\Omega(m)$.
\end{lemma}

\begin{proof}
By Lemma~\ref{lem:lattice-rational}, $\Gamma\subset\G(k)$. The lattice is finitely generated, so its generators and their inverses are integral outside finitely many places in a fixed faithful $k$--model, and the level $K_f$ has full integral factors outside a finite set. By the Chebotarev theorem, we may choose $v$ outside these sets and the bad-model places, of residue characteristic at least five, and split in the CM splitting field $E$ of $\G$. The compatible integral model at $v$ is split Chevalley, and the stated conditions follow.

Inside $\Delta_0\subset\Omega$, the only new condition in $\Delta(m)$ is $\delta_v\in K_v(m)$. As $\Gamma_v\subset K_v$ and $K_v(m)$ is normal in $K_v$, this defines a normal subgroup of $\Gamma$. Reduction embeds $\Delta_0/\Delta(m)$ in $K_v/K_v(m)$. Smooth reduction and the order of the finite Chevalley group give
\begin{align*}
[K_v:K_v(m)]&=|F_4(\F_q)|\,q^{52(m-1)},\\
|F_4(\F_q)|&=q^{24}(q^2-1)(q^6-1)(q^8-1)(q^{12}-1)<q^{52},
\end{align*}
(see \cite[\S9, Theorems~24--25]{Steinberg}). This proves \eqref{eq:normal-index}. Since $\Delta_0$ has finite index in $\Omega$, its intersection with $\Omega(m)$ has finite index there. Finally an element of $\bigcap_m\Delta(m)$ is the identity at $v$, and a faithful rational matrix representation makes it the identity globally.
\end{proof}

\subsection{The unitary module generated by a cycle}

For each sufficiently small compact open subgroup $K_f<\G(\A_{k,f})$, put $M_{K_f}=(\G(k)\cap K_f)\backslash X$. Strong approximation away from the archimedean places identifies this with the adelic locally symmetric quotient
\[
\G(k)\backslash\G(\A_k)/(K_\infty K_f),
\]
since $\G$ is simply connected and $G_\infty$ is noncompact. We shall also use strong approximation away from the single finite place $v$, where $\G(k_v)$ is split and noncompact. Both applications are covered by \cite[Theorem~2.3]{RapinchukStrong}.

Let
\[
\mathcal Z^{12}(M_{K_f}):=\PD\bigl(\mathcal Z_4(M_{K_f})\bigr),\qquad \mathcal Z^{12}_{\mathrm{cong}}:=\varinjlim_{K_f}\mathcal Z^{12}(M_{K_f})\otimes_\Q\C,
\]
where the transition maps are pullbacks. A pullback of a cycle dual is the sum of the duals of its fiber-product components, so these maps preserve the stated subspaces, and they are injective by transfer. Finite-adelic right translation preserves this direct-limit space. In a connected quotient, such a translation is realized using a rational conjugacy and finite covers, and the conjugated subgroup is again first type. The isometry is induced by an element of the connected group $G_0$, so it preserves the orientation of $X$ and commutes with Poincar\'e duality. It also preserves complex orientations, since on a complex surface a complex structure and its conjugate induce the same orientation. Equivalently, the associated Hecke correspondences are compositions of finite-cover pullback, a locally symmetric isomorphism, and transfer, each preserving the span of these cycle duals.

\begin{lemma}[No invariant vectors in degree twelve]\label{lem:no-invariants}
Let $w$ be a harmonic degree-twelve cochain at a finite level $K^vK_v$ whose coefficient functions are right-$\G(k_v)$--invariant. Then $w=0$.
\end{lemma}

\begin{proof}
Since $\G(\A_k) = \G(\A_k^{v}) \times \G(k_{v})$, the value of the coefficient functions of $w$ are completely determined by their values at $\G(\A_k^{v})$. Rational left invariance and density of $\G(k)$ in $\G(\A_k^v)$ then force each coefficient function to be constant. Here we use strong approximation away from the place $\nu$. Constant cochains are the invariant differential forms on $X$, equivalently the cohomology of its compact dual. The compact Cayley plane has cohomology only in degrees $0,8,16$ \cite[\S3.2, Proposition]{SchwermerCycles}, so there is no such cochain in degree twelve.
\end{proof}

\begin{lemma}\label{lem:unitary-cycle-space}
Fix $K^v$ and a nonzero class $\zeta\in\mathcal Z^{12}(M_{K^vK_v})\otimes_\Q\C$. The algebraic span
\[
W_{\mathrm{alg}}=\spn_\C\{g\zeta:g\in\G(k_v)\}\subset\mathcal Z^{12}_{\mathrm{cong}}
\]
has a unitary Hilbert completion $W$ such that $W^{\G(k_v)}=0$, $W^{K_v}\neq0$, and for every $m\geq1$,
\begin{equation}\label{eq:geometric-fixed-space}
W^{K_v(m)}\subset\mathcal Z^{12}(M_{K^vK_v(m)})\otimes_\Q\C.
\end{equation}
In particular these fixed spaces are finite-dimensional.
\end{lemma}

\begin{proof}
By the Hodge Theorem, each cohomology class has a unique harmonic representative. Using these unique harmonic representatives, one can obtain an induced inner product for the space $\mathcal{Z}^{12}(M_{K^v K_v})\otimes_{\Q}\C$, which we then normalize by $\vol(M_{K_f})$ so that pullback through a finite local-isometric cover is an isometry for these products. More intrinsically, since $[G]=\G(k)\backslash\G(\A_k)$ is compact, we may use probability Haar measure on $[G]$ and realize the space $\mathcal{Z}^{12}(M_{K^v K_v})\otimes_{\Q}\C$ inside the relative complex
\[
\Bigl(L^2([G])\otimes\textstyle\bigwedge^{12}\fp^*\Bigr)^{K_\infty}.
\]
Its distributionally harmonic subspace is closed and preserved by finite-adelic right translation, which is unitary and commutes with the archimedean differential operators. At a fixed finite level, elliptic regularity on the compact locally symmetric quotient identifies this subspace with the finite-dimensional space of smooth harmonic forms. Thus the Hilbert completion of the union of the degree-twelve harmonic cohomology spaces has the usual finite-level cohomology as its compact-open fixed spaces. We take $W$ to be the closure of $W_{\mathrm{alg}}$ in this realization. It is fixed by $K^v$, and $\zeta$ supplies a nonzero $K_v$--fixed vector. A vector of $W$ fixed by $\G(k_v)$ is fixed by $K^vK_v$, hence is a smooth harmonic cochain by finite-level regularity, which vanishes by Lemma~\ref{lem:no-invariants}. This proves that $W^{\G(k_v)} = 0$. 

It remains to verify that Hilbert completion does not enlarge the geometric fixed spaces. Let $e_m$ denote the averaging projection over $K_v(m)$. Every vector of $W_{\mathrm{alg}}$ is smooth for the finite-adelic action, and its orbit under $K_v(m)$ is finite because its stabilizer in that compact group is open. Consequently $e_mW_{\mathrm{alg}}$ consists of finite linear combinations of geometric classes and is contained in the finite-level space on the right of \eqref{eq:geometric-fixed-space}. To justify descent to that level, represent any such invariant class at a common normal finite-index refinement and average over the finite deck group. Cohomological transfer takes cycle duals to cycle duals, so the descended class is again in the cycle span. The image $e_mW_{\mathrm{alg}}$ is dense in $e_mW=W^{K_v(m)}$ and is a linear subspace of a finite-dimensional cohomology group, hence closed. This proves \eqref{eq:geometric-fixed-space} and finite-dimensionality.
\end{proof}

\subsection{The normal-cover bound}

\begin{theorem}[Explicit depth and covering bounds]\label{thm:explicit-growth}
Let $\Gamma<F_4^{-20}$ be cocompact. Choose a torsion-free congruence level $\Omega=\G(k)\cap K_f$ with a nonzero first-type surface class, a torsion-free normal subgroup $\Delta_0\triangleleft_f\Gamma$ contained in $\Gamma\cap\Omega$, and a good place $v$ as in Lemma~\ref{lem:rational-normal-tower}. Write $\ell=[\Gamma:\Delta_0]$ and $q=|\F_v|$. For the nested residual normal subgroups $\Delta(m)$ of \eqref{eq:normal-depth-groups}, every odd $m\geq1$ satisfies
\begin{equation}\label{eq:explicit-cycle-growth}
z_4(M_{\Delta(m)})\geq1+(q-1)q^{8m-1},\qquad [\Gamma:\Delta(m)]<\ell q^{52m}.
\end{equation}
For each $s\geq1$, one of these covers has $s$ independent first-type surface classes and
\begin{equation}\label{eq:explicit-cover-cost}
[\Gamma:\Delta(m)]\leq\ell q^{104}\left(\frac{qs}{q-1}\right)^{13/2}.
\end{equation}
Such initial data exist in every cocompact commensurability class.
\end{theorem}

\begin{proof}
Proposition~\ref{prop:fixed-plane-period} supplies a nonzero surface class at the torsion-free group $\Delta_a$, which is the intersection of $\G(k)$ with a compact open subgroup of $\G(\A_{k,f})$, so a level $\Omega$ as in the statement exists. Let $\zeta$ be the Poincar\'e dual of one nonzero surface class there. Lemma~\ref{lem:unitary-cycle-space} gives a unitary $\G(k_v)$--module with a nonzero $K_v$--fixed vector and no invariant vectors, and Proposition~\ref{prop:local-growth} applied to that module yields
\[
\dim_\Q\mathcal Z^{12}(M_{\Omega(m)})\geq1+(q-1)q^{8m-1}.
\]
The use of rational dimension is valid, since these subspaces are spanned by rational cycle duals and their complexifications have the same dimension. Pullback from $\Omega(m)$ to its finite-index subgroup $\Delta(m)$ is injective and preserves the cycle span. This gives the first bound in \eqref{eq:explicit-cycle-growth}. The second bound is given in Lemma~\ref{lem:rational-normal-tower}.

Choose the smallest odd $m\geq1$ for which $(1-q^{-1})q^{8m}\geq s$. If $m>1$, minimality gives
\[
q^{8(m-2)}<\frac{qs}{q-1},
\]
from which it follows that 
\[q^{52m} = q^{52(m-2) + 104} < q^{104}(\frac{qs}{q-1})^{13/2}.\]
For $m=1$ the covering bound also holds since $qs/(q-1)>1$. Equation~\eqref{eq:normal-index} then proves \eqref{eq:explicit-cover-cost}. A spanning family of a space of dimension at least $s$ contains $s$ independent members, so the conclusion concerns individual surface classes, not only linear combinations.
\end{proof}
Now we are ready to prove Theorem \ref{thm:growth}. 
\begin{proof}[Proof of Theorem~\ref{thm:growth}]
Choose $\Omega$ as above and a fixed torsion-free normal subgroup $\Delta_0\triangleleft_f\Gamma$ contained in $\Gamma_*\cap\Gamma\cap\Omega$. When surfaces have been prescribed, first apply Theorem~\ref{thm:prescribed} to the finite collection and require $\Delta_0$ to lie in the resulting subgroup as well. This is one fixed normal-core operation, before the place and depth are chosen, and all further $\Delta(m)$ then retain the nonzero pullback components.

Put $\Delta_n=\Delta(2n-1)$. Lemma~\ref{lem:rational-normal-tower} gives normality, nesting, torsion-freeness, and trivial intersection. Equations~\eqref{eq:explicit-cycle-growth} imply
\[
z_4(M_{\Delta(m)})\geq(1-q^{-1})q^{8m}\geq(1-q^{-1})\ell^{-2/13}[\Gamma:\Delta(m)]^{2/13}.
\]
Equation~\eqref{eq:explicit-cover-cost} gives the asserted cost for $s$ independent classes. Finally $z_4\leq b_4=b_{12}$.
\end{proof}

\begin{remark}
The constants above are explicit in the chosen initial data. The existence of those data does not by itself give an efficient algorithm for finding them. Neither the growth proof nor the passage from congruence levels to the original lattice assumes the congruence subgroup property.
\end{remark}

The normalized growth result in Proposition \ref{prop:zero-density} follows almost directly. 
\begin{proof}[Proof of Proposition~\ref{prop:zero-density}]
The closed manifold $M_\Lambda$ has a finite CW structure. L\"uck's approximation theorem \cite[Theorem~0.1]{LuckApproximation} applies to the nested normal finite covers and gives
\[
\lim_n\frac{b_j(\Lambda_n)}{[\Lambda:\Lambda_n]}=b_j^{(2)}(M_\Lambda).
\]
For a compact quotient of a symmetric space of noncompact type, these $L^2$--Betti numbers vanish outside the middle degree \cite[Theorem~1.1(a)]{Olbrich}. Here $\dim_\R X=16$ and the middle degree is eight, so degrees four and twelve both have zero limit.
\end{proof}

Applied inside the fixed torsion-free group $\Delta_0$, this proposition shows that the towers of Theorem~\ref{thm:growth} satisfy simultaneously
\[
b_4(\Delta_n)=b_{12}(\Delta_n)\longrightarrow\infty,\qquad \frac{b_4(\Delta_n)}{[\Gamma:\Delta_n]}\longrightarrow0.
\]
Changing from $\Delta_0$ to $\Gamma$ changes the normalized expression only by the fixed factor $[\Gamma:\Delta_0]$. The result concerns these normalized Betti numbers in every residual normal tower, whereas the positive power lower bound is proved for the specific towers constructed above.

\section{Scope of the geometric conclusion}\label{sec:scope}
In this final section, we discuss the scope and  limitations of our geometric conclusion. 
\subsection{Homological transfer and pullbacks of closed forms}

For $p\colon M_\Delta\to M$ and $N\times_MM_\Delta=\coprod_bN_b$, naturality of homological transfer gives
\begin{equation}\label{eq:transfer}
\tr_p(i_*[N])=\sum_b(i_b)_*[N_b].
\end{equation}
If the original class is zero, the sum in \eqref{eq:transfer} is zero even though every individual summand is nonzero in the cover supplied by Theorem~\ref{thm:prescribed}. In that situation there must be at least two components. For any closed four-form $\omega$ already on $M$,
\[
\int_{N_b}i_b^*p^*\omega=\deg(N_b\to N)\int_Ni^*\omega.
\]
Thus a zero period cannot be repaired merely by pulling back the same form. In \eqref{eq:cover-period}, the detecting form comes instead from the auxiliary arithmetic quotient $M_a$ produced by the nonzero residual period, and it need not descend to $M$. This is precisely how deeper covers can detect previously null-homologous surfaces.

\subsection{First type, second type, and the role of the compact factor}

The proof is for the short $A_2$ transvection group $\Hg$, not for an unspecified scalar period on its entire $A_2+A_2$ stabilizer. The long factor fixes the plane pointwise and is compact at infinity. Passing to the actual short factor keeps the same complex-hyperbolic tangent geometry and gives a compact arithmetic surface. Its splitting over $E$ is what places it in the derived Levi to which Proposition~\ref{prop:short-CT} applies.

For a first-type unitary group, $\Hg_E\cong\SL(3)$, so Lemma~\ref{lem:rational-placement} applies regardless of whether the subgroup was originally presented by an octonion subfield. This is why the result extends beyond the explicit construction in Proposition~\ref{prop:arithmetic-existence}.

The remaining possibility of an $A_2$ cycle group is what we call the \textbf{second-type} group $\Hg=\SU(D,\ast)$, with $D/E$ a central division algebra of degree three. Its base change is $\Hg_E\cong\SL(1,D)$ and is not split. It cannot be rationally conjugate to the split short $\SL(3)$ Levi subgroup used here, so the parabolic constant-term argument does not establish the prescribed-surface theorem for these subgroups. Reduction of the ambient Albert algebra is not a justification for declaring all of its unitary subgroups first type. No claim about nonbounding lifts of an arbitrary second-type surface is included in the theorems above.

The existential assertion for every ambient lattice does not depend on this distinction, however, since the first-type surfaces needed for Theorem~\ref{thm:main} already occur in every compact arithmetic class. We produce a nonzero complex-hyperbolic fundamental class and its degree-twelve Poincar\'e dual, without asserting that such classes span the entire fourth homology group.

\raggedbottom

\vspace{2em}

\noindent Department of Mathematics, Purdue University, West Lafayette, IN 47907

\noindent Baiying Liu \texttt{liu2053@purdue.edu}

\noindent D. B. McReynolds \texttt{dmcreyno@purdue.edu}

\noindent Brian Wen \texttt{wen190@purdue.edu}

\end{document}